\documentclass[preprint,5p,twocolumn,authoryear]{elsarticle} 
\usepackage{amssymb}
\usepackage{amsmath}
\usepackage{xcolor}
\usepackage{hyperref}
\begin{document}

\begin{frontmatter}
\title{Battery-electric ship family design via regularized log-convex optimization}
\author{Antti Ritari\corref{cor1}}
\cortext[cor1]{Corresponding author}
\ead{antti.ritari@aalto.fi}
\author{Jani Romanoff}
\affiliation{organization={Marine and Arctic Technology, Department of Energy and Mechanical Engineering, Aalto University},
            city={Espoo},
            country={Finland}}

\begin{abstract}
A \textit{ship family} is a group of ships sharing common hull blocks and components. The common elements form a \textit{platform}, and ships derived from it are called \textit{variants}. The design of a platform-based ship family is an optimization problem that involves \textit{jointly} deciding the platform configuration, size classes of platform elements, and non-platform parameters of each variant. The objective is to balance the inherently conflicting goals of maximizing family commonality and meeting unique route requirements and operator preferences. We present a \textit{log-convex} nonlinear optimization problem formulation, with a regularization term that encourages commonality within the family. This originally nonconvex problem has a special structure because it becomes convex under a change of variables and can then be solved efficiently and reliably. Our implementation targets battery-electric ro-pax ferry family design for the northern Baltic Sea region. Results show that we can introduce a commonality degree of 45\% with negligible performance degradation compared to fully customized designs. Moreover, our approach scales well, as problems with over a thousand degrees of freedom in platform configuration are solved in a few seconds. Implementation code is available at \url{http://www.github.com/ajritari/ship-family}.
\end{abstract}
\end{frontmatter}
\tableofcontents
\clearpage
\section{Introduction}
Direct electrification has emerged as the most viable zero-emission pathway for short-sea liner shipping segments.
Even today, electrification of northern European ro-pax routes of less than 350 nautical miles is economical \citep{GRR+26}. 
With the projected halving of Li-ion battery pack prices every five years and increasingly strict FuelEU Maritime and ETS regulations, electrification will be the most competitive option for all ro-pax routes by the mid-2030s.
For ship operators, the rapid transition to all-electric shipping is a source of new complexity and upfront cost. 
As few reference ships exist, engineering a new fully customized battery-electric ship is expensive and risky. 
In the ferry segment, many operators are small and lack an in-house technical department that can manage the procurement of complex new ships. 
Often, the local shipyard with which a shipowner has a longstanding relationship is unable to deliver a series of fully electric ships at a rapid pace. 

For these reasons, many ship operators will prefer acquiring platform-based ships over fully customized one-off designs. 
Platform strategy has been conventionally realized as a standardized hull form that is shared by all variants. 
The Visentini family is one example of an application of a standard hull form in the conventional combustion engine ro-pax ferry segment \citep{Hviid24}.
The bow, stern, and machinery arrangement are standard platform elements, while the overall length can vary by stretching the straight midship section. 
In the ferry segment, the number of cabins and interior design are also customized according to route-specific requirements and operator preferences.
With the use of a standardized hull form, the platform configuration is predetermined and the family design problem reduces to optimizing platform attributes.

We address the problem of designing a platform-based ship family in a more ambitious setting. Our starting point is a set of routes for a particular type of liner shipping service (e.g., battery-electric ro-pax ferry routes in one or more geographical regions) with distinct requirements on each route. We relax the assumption of a predetermined platform and instead aim to identify which design elements belong to the platform and in which variants they are used. The design task is then to simultaneously determine: (i) design elements that are common between two or more variants (platform configuration); (ii) size classes of each common element; (iii) attributes of common elements, for each size class; and (iv) attributes of all customized (i.e., non-platform) design elements.

Joint optimization of platform configuration and variant attributes is a computationally complex task. First, ship design is characterized by strongly coupled, nonlinear relations between subdomains, which are exacerbated by large battery installations. This prevents decoupling into independent subproblems. Furthermore, the design of each variant in the family is dependent on all the others via the platform. Another computationally expensive task is platform selection, which is high-dimensional and inherently combinatorial. Consider a set of $n$ variants. The total number of set partitions across all possible block counts is the Bell number $B_n$, which grows rapidly: $B_5=52$, $B_{10}=115,975$, and $B_{15}>10^9$. Each design variable can induce any of these partitions. It is then evident that exhaustive enumeration of all the configurations is too expensive in most practical design studies.

We develop a convex formulation for the problem of \textit{joint} platform configuration and ship attribute optimization. We first formulate a ship design model using \textit{posynomial} functions. This special class of (possibly nonlinear and nonconvex) functions has the favorable property of becoming \textit{convex} under a logarithmic variable change. We then refer to an optimization problem defined by posynomials as a \textit{log-convex} problem. Since the transformed log-convex problem is convex, we can solve it efficiently and scale the optimization to large family sizes that are common in realistic design scenarios. Then, through a series of steps, we show how to encourage commonality in the ship family using an $\ell_1$-regularization term. We apply our method to design a battery-electric ro-pax ferry family for 12 diverse routes in the northern Baltic Sea region. Computational experiments show that our approach scales well, as this instance with over a thousand degrees of freedom in platform configuration is solved in a few seconds.
\section{Related work}
\subsection{Conventional ro-pax platforms}
\begin{figure*}
\centering
\includegraphics[width=0.9\textwidth]{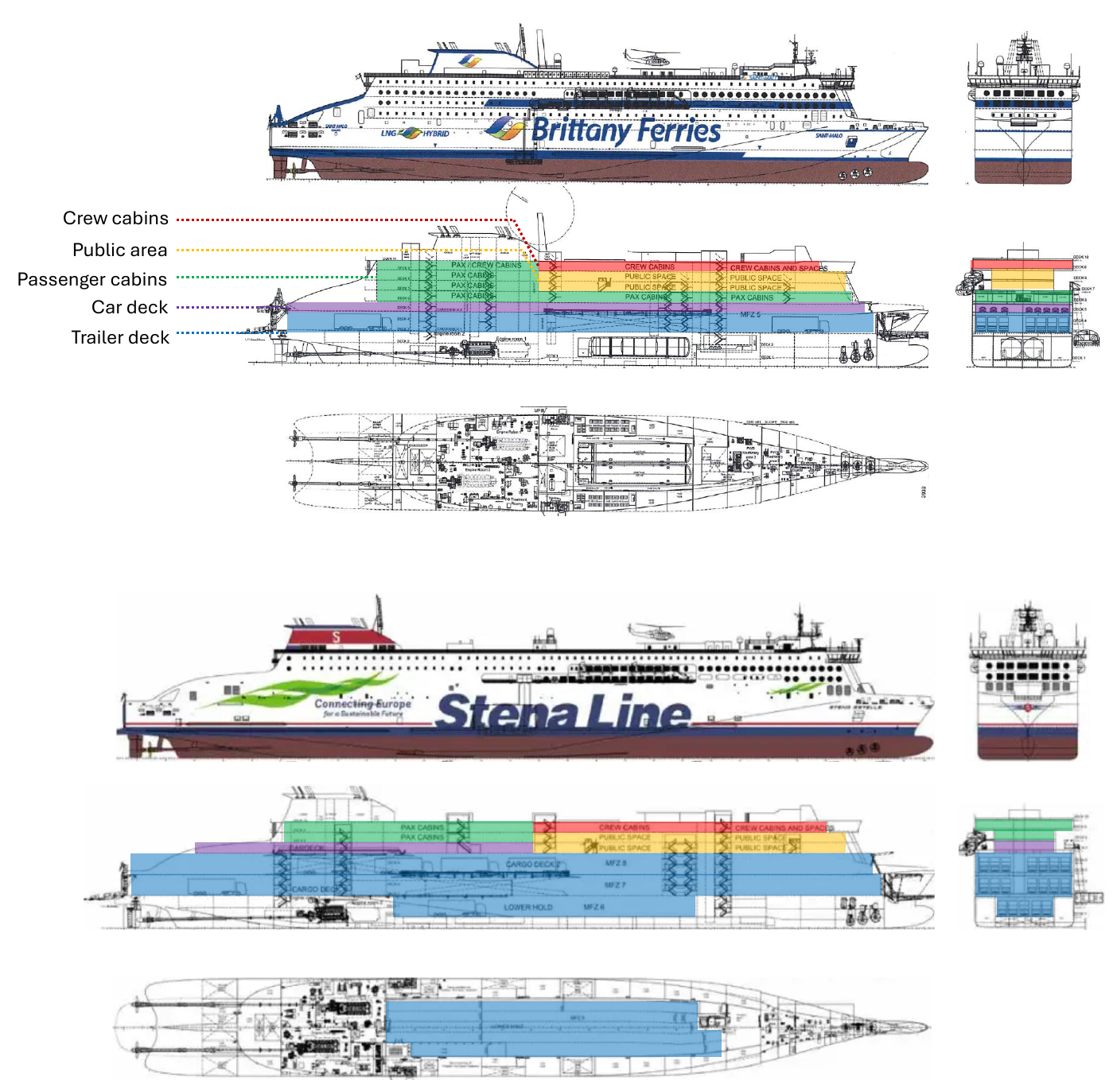}
\caption{Long and short variants of the E-Flexer platform. Adapted from \cite{Hviid25}.}\label{fig:eflex}
\end{figure*}
Platform-based design is not a new idea in the ro-pax segment.
The \textit{Visentini} family comprises 30 ro-pax ships delivered between 1997 and 2024 by the Italian shipyard Cantiere Navale Visentini \citep{Hviid24}.
This class was originally developed for the Mediterranean market, where ship operators have not traditionally demanded highly customized cruise-oriented ships.
All the ships in the series share the same basic monohull form with twin-screw propulsion and a single main engine driving each shaft. 
The main and upper cargo decks are full-length double-height trailer decks.
A third trailer deck lies in the lower hold on the tank top.
Loading takes place only via a stern ramp because a bow door option is excluded from the platform. 
The first 26 units have the same overall length of 186.5 meters and a beam of 25.6 meters.
Two units have been constructed with extended midship sections and an overall length of 203.3 meters.
While the hull is standardized, the superstructure has been adapted to passenger capacities ranging from 270 to 1600 and cabin bed capacities from 0 to 920.

In the last decade, the \textit{E-Flexer} family has emerged as another successful series-produced conventionally propelled ro-pax platform. 
This concept was developed by the Swedish ship operator Stena Line in collaboration with the shipyard CMI Weihai in China.
Since 2019, five units have been delivered to Stena's own routes and ten delivered to or ordered by other operators (including those units currently under construction) for long-term charter \citep{Hviid25}.
These 15 units share the same beam of 27.8 meters, but there are nine distinct variations in the overall length (from 194.7 to 239.7 meters) and layout above the main deck. 
While all the Visentini variants have two full-length double-height trailer decks, only some E-Flexer variants incorporate the upper trailer deck. 
This space is instead configured into various combinations of passenger cabins and car decks (Fig. \ref{fig:eflex}).
Another key difference from Visentini is the standard bow door and forecastle ramp, which enable two-level drive-through. 
The E-Flexer class has been successfully deployed on routes with very different profiles, from a short 22-nautical-mile shuttle service to a 550-nautical-mile overnight cruise \citep{Holthof20}.

The discussion above implies a trend toward increasing market demand for cost-efficient and rapidly delivered standard designs in the ro-pax segment. However, all the currently available platforms use conventional fossil-fuel propulsion supplied with diesel or natural gas. The high energy density of these hydrocarbon fuels removes the need to consider the route length in the platform design. The shift to fully battery-electric platforms imposes a new design challenge because the weight and volume of battery spaces have nontrivial variations by route length. In this paper, we introduce a method capable of designing an optimal platform-based ship family in the presence of the strong recursive design relations introduced by large battery installations. 
\subsection{Mathematical optimization approaches}
Decision problems arising in platform-based ship family design can be addressed systematically by mathematical optimization methods. 
\cite{CE17} develop a model for designing a modular offshore support vessel that can change its capabilities through reconfiguration of task modules. 
The hull serves as the main body with interfaces to ship and task modules. 
There is a predefined set of alternative main bodies, each with unique capabilities, interfaces, and cost. 
Binary decision variables encode the selection of the main body and module configuration. 
This formulation is a large linear integer programming problem that is very expensive to solve unless only a few main body options are used. 
Another challenge is that a proper definition of the set of predetermined main bodies relies on the expertise of the engineer building the model. 
Unless the engineer can estimate in advance which main body options are near-optimal, the solution quality will be poor. 

The follow-up work by \cite{CEC18} focuses on the same adaptable offshore support vessel design problem as \cite{CE17}, but relaxes the fixed set of main bodies.
This formulation assigns the hull principal dimensions and a number of other key characteristics as continuous decision variables.
Nonlinear equations model platform capabilities and the underlying physics.
A metaheuristic derivative-free evolutionary algorithm is deployed to seek approximate solutions to this strongly nonlinear and combinatorial problem. 
While evolutionary algorithms can approximately solve very general problems, they are also characterized by well-known deficiencies: computational inefficiency, poor convergence near the optimum, the need to specify tight variable bounds, and reliance on the user's skill in hyperparameter tuning \citep{MN21}.
In this paper, we show that the nonlinearities can be written in a special \textit{posynomial} form, with only a minor sacrifice in fidelity. 
The resulting optimization problem defined by posynomials can be transformed into a convex form and provably solved to global optimality using a free off-the-shelf solver that requires no initial guesses or hyperparameter tuning.

The works of \cite{CE17} and \cite{CEC18}, discussed above, deal with the design of an \textit{operation} platform, which denotes common parts that allow an individual ship to be reconfigured. The aim of this paper is instead to investigate the optimal configuration of multiple products from common parts. It therefore aims to develop a \textit{product} platform. \cite{CMK13} investigate optimal commonality decisions (i.e., ship product family architecture) for Coast Guard cutter fleets. The starting point of this work is an in-house ship design synthesis model. Since this synthesis model does not return analytical gradients, it is called as an external routine in a derivative-free evolutionary algorithm. The authors limit their analysis to only two variants. In the present paper, we use analytical models that are expressed in terms of \textit{posynomials}. These special functions can be transformed to a standard convex form that also admits analytical gradients \citep{ADB19}. While the method by \cite{CMK13} becomes too expensive for families with more than a few variants, our approach scales easily to large family sizes.

Our previous works \citep{RMT23,RRT26}, and the closely related work on sailboat design by \cite{CT25}, were, to our knowledge, the first to illustrate the favorable log-convex structure of conceptual ship design optimization problems. The aircraft design model by \cite{HA14} is also conceptually similar. In \cite{RMT23, RRT26}, all the hydrostatic and hydrodynamic calculations apply to a hull with fixed block, waterplane area, and prismatic coefficients. In this approach, a standard hull form is scaled to a box with the same dimensions as the principal dimensions of the hull. However, this simple scaling is invalid in platform design optimization, because the ratio of the straight midship section length to overall length is not predetermined. In this paper, we extend the naval-architectural calculations (compatible with log-convex optimization) to hulls of variable midship length.
\subsection{\texorpdfstring{$\ell_1$}{l1}-norm heuristic for encouraging sparsity} \label{sec:lasso}
The problem of platform selection is analogous to \textit{regressor selection} in machine learning and statistics. Consider a matrix $\mathbf{A}\in\mathbb{R}^{m\times n}$ and a vector $\mathbf{b}\in\mathbb{R}^m$ that is to be fitted by a linear combination of $k<n$ columns of $\mathbf{A}$. The problem is to minimize the residual $\lVert \mathbf{Ax}-\mathbf{b} \rVert_2^2$ such that $k$ columns of $\mathbf{A}$ are selected (i.e., $k$ elements of the coefficient vector $\mathbf{x}$ are nonzeros). This is a difficult combinatorial problem, as with just $n=50, k=5$ there are over a million patterns of $\mathbf{x}$ with $k=5$ nonzero entries \citep[Section 6.3]{BV04}.

LASSO (least absolute shrinkage and selection operator) \citep{Tib96} is a method that uses regularization with an $\ell_1$-norm to promote sparsity of $\mathbf{x}$,

\begin{equation} \label{eq:lasso}
    \underset{\mathbf{x}}{\text{minimize}}\quad \lVert \mathbf{Ax}-\mathbf{b} \rVert_2^2 + \lambda \lVert \mathbf{x} \rVert_1.
\end{equation}
This problem is convex and is easy to solve even for very large $n$. By varying the parameter $\lambda$, we can find a particular solution with $k$ nonzero entries of $\mathbf{x}$. This serves as an approximate solution to the original hard combinatorial problem. Iteratively reweighted $\ell_1$-regularization \citep{CWB08} can achieve moderate improvements over the basic LASSO.

Adding an $\ell_1$-regularizer is not always feasible because it can break some favorable structure of the problem. For example, a posynomial objective function cannot be transformed into a convex form if an $\ell_1$-term penalizing the difference between two variables is added to promote equality between them. \cite{ML10} deal with a log-convex sparse network structure identification problem. The authors perform a linear change of variables for the link weights and find a feasible regularizer that drives the new variables to unity. In this paper, we take a similar approach and apply regularization terms that drive ratios of two variables to unity. We show that, under a logarithmic change of variables, the regularizer becomes an $\ell_1$-norm as in LASSO \eqref{eq:lasso}.
\section{Problem formulation}
In this and the following section, we describe the ship family design problem and its convex approximation. 
The presentation is focused on the general structure of the problem without specifying a particular ship type or modeling fidelity. 
Later, in Section \ref{sec:desig_model}, we give a detailed example of a battery-electric ro-pax ferry application.
\subsection{Log-convex design model} \label{sec:logcvx_model}
We consider the problem of designing $n$ ship variants, indexed by $i\in\{1,\ldots, n\}=\mathcal{N}$. With each ship $i$, we associate a vector of decision variables $\mathbf{x}_i\in\mathbb{R}^d_{++}$.

A ship \textit{design model} is a set of constraints imposed on the decision variables $\mathbf{x}_i$ of each ship $i$. The constraints encode the underlying physics and naval-architectural principles governing ship design (e.g., force balances and stability), as well as engineering limits (e.g., structural stress). In this paper, we use constraints that are defined by a special class of nonlinear functions, called \textit{posynomial} functions. These originally nonconvex functions take a favorable \textit{convex} form under a logarithmic change of variables \citep{BKV+07, ADB19}.

We first define a \textit{monomial} function $f:\mathbb{R}^d_{++}\rightarrow\mathbb{R}$,
\begin{equation*}
    f(\mathbf{x})=bx_1^{a^{(1)}}x_2^{a^{(2)}}\cdots x_d^{a^{(d)}},
\end{equation*}
where $b>0$ is a constant multiplier and $a^{(j)}\in\mathbb{R}$, $j=1,\ldots,d$, are constant exponents. 
A sum of monomials is called a \textit{posynomial}
\begin{equation} \label{eq:posy}
    g(\mathbf{x}) = \sum_{k=1}^K b_k x_1^{a^{(1)}_k}x_2^{a^{(2)}_k}\cdots x_d^{a^{(d)}_k},
\end{equation}
where $b_k > 0$ and $a^{(j)}_k\in\mathbb{R}$, $j=1,\ldots,d, k=1,\ldots,K$.

A ship design model is a set of $m$ posynomial inequality constraints,
\begin{equation} \label{eq:posy_ineq}
    g_{il}(\mathbf{x}_i)\leq 1, i=1,\ldots,n, l=1,\ldots,m,
\end{equation}
where $g_{il}$ are posynomials,
\begin{equation} \label{eq:design_model_posy}
    g_{il}(\mathbf{x}_i) = \sum_{k=1}^{K_l} b_{ikl} x_{i1}^{a^{(1)}_{ikl}}x_{i2}^{a^{(2)}_{ikl}}\cdots x_{id}^{a^{(d)}_{ikl}}.
\end{equation}

Any inequality $h(\mathbf{x})\leq 1$, where $h$ is obtained from posynomials using 
\begin{itemize}
    \item multiplication, 
    \item pointwise maximum, 
    \item or raising to a constant positive power,
\end{itemize}
can be rewritten as a system of posynomial inequalities \citep{BKV+07}. This property makes the form \eqref{eq:posy_ineq} very expressive and allows accurate modeling of complex nonlinear physical relations present in ship design.

\subsection{Commonality constraint} \label{sec:comm_constr}
We label $x_{ij}$ for $j=q+1,\ldots,r$ (where $1 \leq q < r \leq d$) as \textit{design} variables of ship $i$. Design variables $x_{ij}$ and $x_{i'j}$ form a \textit{commonality pair} when $(i,i')\in \mathcal{C}$. Here
\begin{equation*}
    \mathcal{C}=\{(i,i') \in \mathcal{N}\times\mathcal{N} \mid i'>i\}
\end{equation*}
is the set of all pairs of ships. For example, if we have $n=4$, then 
\begin{equation*}
     \mathcal{C} = \{(1,2), (1,3), (1,4),(2,3), (2,4), (3,4)\}.
\end{equation*}

We want to impose a constraint that forces at least $p$ pairs to equality, $x_{ij}=x_{i'j}$, i.e. ships $i$ and $i'$ share the same value of the design variable $j$. For this purpose, we define the indicator function $I: \mathbb{R}_{++} \times \mathbb{R}_{++} \rightarrow \{0,1\}$,
\begin{equation} \label{eq:indicator}
    I(x_1,x_2)= \begin{cases}
  1 & x_1 = x_2 \\
  0  & \text{otherwise}.
\end{cases}
\end{equation}
Then we can write
\begin{equation} \label{eq:com_int}
    \sum_{j=q+1}^r \sum_{(i,i')\in \mathcal{C}}  I(x_{ij},x_{i'j}) \geq p.
\end{equation}
This counting of individual design variable matches in ship pairs can be easily reformulated as counting shared physical components. Each hull block or component is first associated with a particular set of design variables. A new indicator function similar to \eqref{eq:indicator} is defined. The function returns $1$ only if all variables associated with a hull block or component take equal values in a ship pair.
\subsection{Performance maximization}
 Let the first $q$ elements of each $\mathbf{x}_i$ denote \textit{performance attributes}. We aim to maximize each attribute $x_{ij}, i=1,\ldots,n,j=1,\ldots,q$ up to a specified goal value $x_{ij}^\text{goal}>0$.
 
\begin{figure}
\centering
\includegraphics[width=0.35\textwidth]{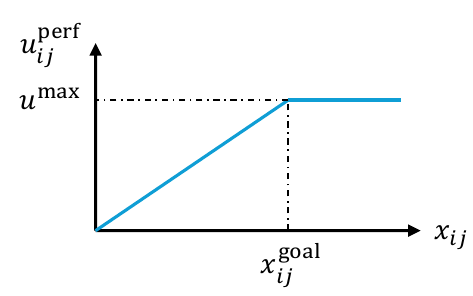}
\caption{The utility function is linearly increasing until the goal value is reached. The zero intercept applies when $\Phi_{ij} = u^\text{max}$.}\label{fig:util}
\end{figure}

\textit{Utility} $u_{ij}^\text{perf}$ is a measure that characterizes the contribution of a performance attribute to overall ship performance when the goal is not reached,
\begin{equation*}
   u_{ij}^\text{perf} = \min\Biggl\{\Phi_{ij} \frac{x_{ij}}{x_{ij}^\text{goal}}-\Phi_{ij}+u^\text{max},u^\text{max}\Biggr\}.
\end{equation*}
Here $\Phi_{ij}>1$ is the slope for $x_{ij} \leq x_{ij}^\text{goal}$, and $u^\text{max} > 1, \Phi_{ij} \geq u^\text{max}$. Figure \ref{fig:util} illustrates that the utility increases linearly until the goal value is reached at $x_{ij} = x_{ij}^\text{goal}$ and then transitions to the region with zero slope.

The overall performance of ship $i$ is the minimum satisfaction among the goals for attributes $j=1,\ldots,q$:
\begin{equation*}
    u_i=\underset{j\in\{1,\ldots,q\}}{\min}\;u_{ij}^\text{perf},
\end{equation*}
but not less than one ($u_i\geq 1$). The overall design objective is to maximize a weighted log-sum of each ship's performance. Let $\xi_{i}>0$ denote the proportion of ship variants of type $i$ in some fleet production plan. Then the objective is
\begin{equation} \label{eq:mission_obj}
    \underset{\mathbf{x}_1,\ldots,\mathbf{x}_n}{\text{maximize}} \; \sum_{i=1}^n \xi_{i} \log u_i.
\end{equation}

We now make the observation that the objective \eqref{eq:mission_obj} can be rewritten as the maximization of a log of a monomial (i.e., a posynomial \eqref{eq:posy} with $K=1$). Let $u_i\in \mathbb{R}_{++},\; i\in \mathcal{N}$ be assigned as new positive decision variables. Due to the product rule of logarithms, the objective takes the form 
\begin{equation} \label{eq:gp_mission}
    \underset{{\mathbf{x}_1,\ldots,\mathbf{x}_n, \mathbf{u}}}{\text{maximize}} \; \log \prod_{i=1}^n u_{i}^{\xi_{i}}.
\end{equation}
The constraints
\begin{equation} \label{eq:obj_constr}
    \begin{aligned}
        &u_{i} + \Phi_{ij} - u^\text{max} \leq \Phi_{ij} \frac{x_{ij}}{x_{ij}^\text{goal}}, \; j=1,\ldots,q,  \\
        & 1 \leq u_{i} \leq  u^\text{max},
    \end{aligned}
\end{equation}
for each $i=1,\ldots,n$, ensure that \eqref{eq:gp_mission} is equivalent to \eqref{eq:mission_obj}.

By adding the ship design constraints \eqref{eq:posy_ineq} and the commonality requirement \eqref{eq:com_int}, we obtain the \textit{commonality-constrained nonconvex} design problem:
\noindent\fbox{\begin{minipage}{\columnwidth}
\begin{equation} \label{eq:int_lcvx}
    \begin{aligned}
        \underset{{\mathbf{x}_1,\ldots,\mathbf{x}_n, \mathbf{u}}}{\text{maximize}} \quad & \log \prod_{i=1}^n u_{i}^{\xi_{i}} \\
        \text{subject to} \quad & u_{i} + \Phi_{ij} - u^\text{max} \leq \Phi_{ij} \frac{x_{ij}}{x_{ij}^\text{goal}}, \\
        & \quad  i\in \mathcal{N}, \; j=1,\ldots,q, \\
        &  1 \leq u_{i} \leq  u^\text{max}, \; i\in \mathcal{N}, \; \\
        &  g_{il}(\mathbf{x}_i)\leq 1, i\in \mathcal{N}, \; l=1,\ldots,m, \\
        & \sum_{j=q+1}^r \sum_{(i,i')\in \mathcal{C}}  I(x_{ij},x_{i'j}) \geq p.
    \end{aligned}
\end{equation}
\end{minipage}}

\section{Regularization}
\subsection{Posynomial regularization terms}
Problem \eqref{eq:int_lcvx} is a hard combinatorial problem because each indicator function in \eqref{eq:com_int} encodes a binary decision. For $n$ ships, there are $n(n-1)/2$ pairs of ships, so the total number of binary decisions is $(r-q)n(n-1)/2$. This large combinatorial search space makes problem \eqref{eq:int_lcvx} intractable for any dimension of practical interest.

We now apply the idea of \textit{regularization} as a heuristic for selecting commonality pairs, inspired by the LASSO method discussed in Section \ref{sec:lasso}. This approach involves augmenting the objective in \eqref{eq:int_lcvx} with terms that penalize deviations from $x_{ij}=x_{i'j}$. Let $ y_{ii'j} \in \mathbb{R}_{++}, (i,i')\in \mathcal{C}, j=q+1,\ldots,r,$ denote new \textit{regularization} variables. The new constraints
\begin{equation} \label{eq:reg_constr}
    y_{ii'j} \geq \frac{x_{ij}}{x_{i'j}}, \; y_{ii'j} \geq \frac{x_{i'j}}{x_{ij}}
\end{equation}
state that $y_{ii'j}$ can be unity only if $x_{ij}=x_{i'j}$, and otherwise $y_{ii'j}>1$.

Let $\lambda>0$ denote a positive constant. The regularization term is a product of the regularization variables raised to powers of negative $\lambda$:
\begin{equation} \label{eq:regu}
    \prod_{(i,i')\in \mathcal{C}} \prod_{j=q+1}^r y^{-\lambda}_{ii'j}.
\end{equation}
By eliminating the hard constraint \eqref{eq:com_int} from \eqref{eq:int_lcvx} and multiplying the objective by the regularizer \eqref{eq:regu}, we obtain the \textit{regularized log-convex} design problem:
\noindent\fbox{\begin{minipage}{\columnwidth}
\begin{equation} \label{eq:reg_lcvx}
    \begin{aligned}
        \underset{{\mathbf{x}_1,\ldots,\mathbf{x}_n, \mathbf{y}, \mathbf{u}}}{\text{maximize}} \quad &  \left( \prod_{(i,i')\in \mathcal{C}} \prod_{j=q+1}^r y^{-\lambda}_{ii'j} \right) \log \prod_{i=1}^n u_{i}^{\xi_{i}} \\
        \text{subject to} \quad & u_{i} + \Phi_{ij} - u^\text{max} \leq \Phi_{ij} \frac{x_{ij}}{x_{ij}^\text{goal}}, \\
        & \quad  i\in \mathcal{N}, \; j=1,\ldots,q, \\
        &  1 \leq u_{i} \leq  u^\text{max}, \; i\in \mathcal{N},\\
        &  g_{il}(\mathbf{x}_i)\leq 1, \; i\in \mathcal{N}, \; l=1,\ldots,m, \\
        & y_{ii'j} \geq \frac{x_{ij}}{x_{i'j}}, \; y_{ii'j} \geq \frac{x_{i'j}}{x_{ij}}, \\ 
        & \quad (i,i')\in \mathcal{C}, \; j=q+1,\ldots,r.
    \end{aligned}
\end{equation}
\end{minipage}}

Notice that the regularizer term creates downward pressure on the objective when $x_{ij}\neq x_{i'j}$ and $y_{ii'j}>1$. Therefore, the regularizer promotes equality of pairs of design variables. By finding a $\lambda$ that corresponds to a solution with $p$ commonality pairs, we also find an approximate solution to \eqref{eq:int_lcvx}.
\subsection{Convex reformulation}
In the following, we demonstrate that the nonconvex problem \eqref{eq:reg_lcvx} allows an exact convex reformulation via a change of variables. Moreover, the product of regularization terms becomes an $\ell_1$-norm in the transformed convex problem.

With a change of variables and constants $\bar{x}_{ij}=\log x_{ij}, \bar{b}_{ikl}=\log b_{ikl}$, the posynomial inequalities \eqref{eq:posy_ineq} take the form
\begin{equation*}
    \begin{aligned}
        &\log \sum_{k=1}^{K_l} \exp \bar{b}_{ikl} \prod_{j=1}^d \exp ({a^{(j)}_{ikl}} \bar{x}_{ij}) \\
        = & \log \sum_{k=1}^{K_l}\exp (\mathbf{a}_{ikl}^T \mathbf{\bar{x}}_i + \bar{b}_{ikl}) \leq 0, \\ 
        & \quad i=1,\ldots,n, \; l=1,\ldots,m.
    \end{aligned}
\end{equation*}
Here the left-hand side of the inequality is a standard log-sum-exp convex function \citep{BV04}. With the variable changes $\bar{u}_{i}=\log u_{i}$ and $\bar{y}_{ii'j}=\log y_{ii'j}$, the constraints \eqref{eq:obj_constr} and \eqref{eq:reg_constr} define convex sets as well.

Consider now the log of the objective in \eqref{eq:reg_lcvx},
\begin{equation} \label{eq:cvx_obj}
    \begin{aligned}
      & \log \Biggl[ \left( \prod_{(i,i')\in \mathcal{C}} \prod_{j=q+1}^r \exp (-\lambda\bar{y}_{ii'j}) \right) \log \prod_{i=1}^n \exp( \xi_i\bar{u}_i) \Biggr] \\
   = \; & \log \bigl( \boldsymbol{\xi}^T\mathbf{\bar{u}}  \bigr)  -\sum_{(i,i')\in \mathcal{C}} \sum_{j=q+1}^r \lambda\bar{y}_{ii'j} \\
   = \; & \log  \bigl( \boldsymbol{\xi}^T\mathbf{\bar{u}} \bigr) -\sum_{(i,i')\in \mathcal{C}} \sum_{j=q+1}^r \lambda \lvert \bar{x}_{ij} - \bar{x}_{i'j} \rvert \\
   = \; & \log  \bigl( \boldsymbol{\xi}^T\mathbf{\bar{u}} \bigr) -\lambda \lVert \mathbf{\bar{x}}^\text{diff}\rVert_1,
    \end{aligned}
\end{equation}
where ${\mathbf{\bar{x}}^\text{diff}}\in \mathbb{R}^{(r-q)\lvert \mathcal{C} \rvert}$ is a vector that stacks $\bar{x}_{ij}-\bar{x}_{i'j}$ over all $(i,i') \in \mathcal{C}$ and $j=q+1,\ldots,r$. The elimination of $\bar{y}_{ii'j}$ follows from the fact that maximizing $-\lambda \bar{y}_{ii'j}$ drives $\bar{y}_{ii'j}$ to its lower bound $\lvert \bar{x}_{ij} - \bar{x}_{i'j} \rvert$. 

Since the $\ell_1$-norm is a convex function (and its negative is concave), the objective \eqref{eq:cvx_obj} to be maximized is a sum of two concave functions. The $\ell_1$-norm is a regularizer that promotes sparsity of the vector $\mathbf{\bar{x}}^\text{diff}$, i.e., it drives the differences $\bar{x}_{ij} - \bar{x}_{i'j}$ toward zero.

With the application of the change of variables discussed above, we obtain the \textit{regularized convex} design problem:
\noindent\fbox{\begin{minipage}{\columnwidth}
\begin{equation} \label{eq:reg_cvx}
    \begin{aligned}
        \underset{{\mathbf{\bar{x}}_1,\ldots,\mathbf{\bar{x}}_n, \mathbf{\bar{u}}}}{\text{maximize}} \quad &   \log  \bigl( \boldsymbol{\xi}^T\mathbf{\bar{u}} \bigr)-\lambda \lVert \mathbf{\bar{x}}^\text{diff}\rVert_1 \\
        \text{subject to} \quad &\log (\exp\bar{u}_{i} + \Phi_{ij}-u^\text{max}) \leq \bar{x}_{ij} \\ 
        & + \log (\Phi_{ij} /{x_{ij}^\text{goal}}), \; i\in \mathcal{N}, \; j=1,\ldots,q, \\
        & 0 \leq \bar{u}_{i} \leq \log u^\text{max}, \; i\in \mathcal{N},\\
        & \log g_{il}(\exp\mathbf{\bar{x}}_i)\leq 0, \; i\in \mathcal{N}, \; l=1,\ldots,m.
    \end{aligned}
\end{equation}
\end{minipage}}
Since this problem is convex, it can be easily solved using a standard off-the-shelf solver. Global optimality is guaranteed without any need for initial guesses, multiple starts, or solver hyperparameter tuning.

We emphasize that the convex problem \eqref{eq:reg_cvx} is \textit{not} a local approximation of the nonconvex problem \eqref{eq:reg_lcvx}. Instead, these two problems are \textit{equivalent} and the globally optimal solution $\mathbf{x}_i^*$ of the nonconvex problem is exactly recovered as $\mathbf{x}_i^*=\exp\mathbf{\bar{x}}^*_i, i=1,\ldots,n$ (given that $\boldsymbol{\xi}^T\mathbf{\bar{u}}>0$ and the objective \eqref{eq:cvx_obj} is defined). On the other hand, the solution of the nonconvex continuous problem \eqref{eq:reg_lcvx} \textit{is} an approximate solution of the original intractable combinatorial problem \eqref{eq:int_lcvx}.

\subsection{Polishing} \label{sec:polish}
While the $\ell_1$-penalty in \eqref{eq:reg_cvx} is very effective at promoting sparsity in $\mathbf{\bar{x}}^\text{diff}$, it also distorts the optimal values of the design variables. \textit{Polishing} is a simple technique that corrects the distortion \citep[Section 6.3]{BV04}. The problem \eqref{eq:reg_cvx} is solved first. Then, for each design variable, we partition the ships into \textit{size classes} by grouping the ships that share the same optimal design variable value (within a small tolerance). Each class $c$ (with two or more ships) of variable $j$ is associated with a new auxiliary \textit{platform} variable $\bar{x}^\text{plat}_{cj}\in \mathbb{R}$. The following new platform equality constraints are enforced,
\begin{equation} \label{eq:plat_constr}
    \bar{x}^\text{plat}_{cj}=\bar{x}_{ij}, \; i\in c,
\end{equation}
for each class $c$ of variable $j$. We then find the optimal undistorted designs by solving the problem \eqref{eq:reg_cvx} again with the added equality constraints and $\lambda=0$.
\subsection{Group sparsity extension} \label{sec:group_sparsity}
As discussed in Section \ref{sec:comm_constr}, we can also define commonality as shared components instead of matches of individual design variables. The regularization terms are then reformulated to promote \textit{group sparsity}, i.e., to drive all log-differences associated with a component to zero simultaneously. 

We label a grouping of design variables a \textit{module} (e.g., a component, assembly, or hull block).
Let $M$ denote the number of modules and let $\mathcal{V}_1,\ldots, \mathcal{V}_M \subseteq \{q+1,\ldots, r\}$ denote sets of decision variable indices associated with the modules. For each ship pair $(i,i')\in \mathcal{C}$ and module $m\in \{1,\ldots,M \}$, we define a new regularization variable $y_{ii'm}\in \mathbb{R}_{++}$. These variables act as upper bounds for ratios of all ship-pair variables belonging to a module,
\begin{equation} \label{eq:module_constr}
    y_{ii'm}\geq \left( \frac{x_{ij}}{x_{i'j}} \right)^{\theta_j}, \quad y_{ii'm}\geq \left( \frac{x_{i'j}}{x_{ij}} \right)^{\theta_j}, \quad j\in \mathcal{V}_m,
\end{equation}
for each module $m$. Here, the weights $\theta_j>0, \;j=q+1,\ldots, r$, are applied to normalize the variables' relative variability across the family. The regularization term with module-specific weights $\lambda_m>0$ then takes the form
\begin{equation} \label{eq:group_reg_lcvx}
    \prod_{(i,i')\in \mathcal{C}} \prod_{m=1}^M y^{-\lambda_m}_{ii'm}.
\end{equation}
A new regularized log-convex problem is obtained from \eqref{eq:reg_lcvx} by replacing \eqref{eq:reg_constr} and \eqref{eq:regu} with \eqref{eq:module_constr} and \eqref{eq:group_reg_lcvx}.

Applying the logarithmic change of variables $\bar{\mathbf{x}}=\log \mathbf{x}$ and $\bar{\mathbf{y}}=\log \mathbf{y}$ transforms the constraints \eqref{eq:module_constr} into $\bar{y}_{ii'm}\geq \theta_j \lvert \bar{x}_{ij}-\bar{x}_{i'j} \rvert, \; j\in \mathcal{V}_m$. The log of the product \eqref{eq:group_reg_lcvx} becomes the sum
\begin{equation} \label{eq:group_reg}
    \begin{aligned}
    & -\sum_{(i,i')\in \mathcal{C}} \sum_{m=1}^M\lambda_m \max_{j\in \mathcal{V}_m} \theta_j \lvert \bar{x}_{ij}-\bar{x}_{i'j} \rvert \\
    =&-\sum_{(i,i')\in \mathcal{C}} \sum_{m=1}^M\lambda_m \lVert \boldsymbol{\Theta}_m \bar{\mathbf{x}}^\text{diff}_{ii'm}\rVert_\infty, 
    \end{aligned}
\end{equation}
where $\bar{\mathbf{x}}^\text{diff}_{ii'm} \in \mathbb{R}^{\lvert \mathcal{V}_m \rvert}$ denotes a log-difference vector with entries $\bar{x}_{ij}-\bar{x}_{i'j}$ for $j\in \mathcal{V}_m$, and $\boldsymbol{\Theta}_m=\text{diag}(\theta_j)_{j\in \mathcal{V}_m}$. Note that the expression \eqref{eq:group_reg} is concave, so the convexity of the problem formulation \eqref{eq:reg_cvx} is preserved.

Consider a case where there is no sharing of module $m$ between the ship pair $(i,i')$, so $\lVert \boldsymbol{\Theta}_m \bar{\mathbf{x}}^\text{diff}_{ii'm}\rVert_\infty>0$. Let $j^*=\text{arg max}_{j\in \mathcal{V}_m} \theta_j\lvert \bar{x}_{ij}-\bar{x}_{i'j}\rvert$ denote the variable with the worst weighted mismatch. Any weighted mismatch for variables other than $j^*$ induces zero additional penalty (for that ship pair and module) if it is equal to or less than the worst mismatch. This allows the optimizer to customize the variable values with no additional penalty (given that the worst weighted mismatch is not exceeded), whereas element-wise regularization with $\ell_1$-norms would induce a penalty in these cases.
   
\section{Data-driven hull modeling}
The design model of the form \eqref{eq:design_model_posy} needs to capture all key naval-architectural principles governing ship design. 
Hydrostatic quantities depend on areas, volumes, and their centers that are enclosed by the hull lines. 
However, the hull form has complex three-dimensional curvature that is not defined by an analytical posynomial model of the form \eqref{eq:posy}. 
In this section, we describe a modeling approach that \textit{scales} and \textit{stretches} a reference hull and fits posynomial models to tabulated data of the reference hull form. 

Note that some symbols used in previous sections are redefined. In particular, we use $x$, $y$, and $z$ to denote coordinates of points in a Cartesian coordinate system.
\subsection{Displacement}
Our starting point is a reference hull form from the same segment as our target ship family (e.g., a twin-screw ro-pax ferry). This reference hull has a known design draft $T^\text{ref}$, waterline beam $B^\text{ref}$, overall length $L^\text{oa, ref}$, and base length $L^\text{base, ref}$ (straight midship section length subtracted from overall length). With the reference hull form available as tabulated data, we can use standard numerical methods to calculate the midship coefficient $C_M^\text{ref}$ and base block coefficient $C_B^\text{base, ref}$.

Consider a new hull with dimensions $T, B, L^\text{oa}$, and $L^\text{base}\leq L^\text{oa}$ that is derived from the reference hull by \textit{scaling} the base hull form and \textit{stretching} the midship section longitudinally. This derived hull has the same form coefficients $C_M^\text{ref}$ and $C_B^\text{base, ref}$. However, it does not have the same block coefficient (or prismatic coefficient) if the length ratio $L^\text{oa}/L^\text{base}$ is different from that of the reference hull. 

We write the block coefficient $C_B$ as a function of the length ratio as
\begin{equation} \label{eq:block_exact}
    C_B = \frac{L^\text{base}}{L^\text{oa}}(C_B^\text{base, ref}-C_M^\text{ref}) + C_M^\text{ref}.
\end{equation}
Noticing that $L^\text{base}/L^\text{oa} \leq 1$ allows us to use a simpler monomial expression
\begin{equation*}
    C_B \approx C_B^\text{base, ref}\left(\frac{L^\text{base}}{L^\text{oa}} \right)^{\left( 1- \frac{C_M^\text{ref}}{C_B^\text{base, ref}}\right)},
\end{equation*}
which equals \eqref{eq:block_exact} when $L^\text{base}/L^\text{oa}=1$, and is a good approximation otherwise. 
\subsection{Hull shape surrogate for positioning constraints} \label{sec:hull_fit}
The hull form of the reference ship is accessed via positions of half-ordinates. Let $N^\text{st}$ denote the number of transverse planes equally spaced between the forward perpendicular and amidships. An odd number $N^\text{wp}$ of horizontal planes are also equally spaced between the keel and the waterline. There are $k=1,\ldots,N^\text{wp}N^\text{st}$ intersections of the planes, with transverse plane position $x_k>0$ (from the forward perpendicular), horizontal plane position $z_k>0$ (from the keel), and half-ordinate position $y_{k}>0$. This data set is expressed as
\begin{equation*}
    \mathcal{H} = \{ ((x_k,z_k),y_{k}) \mid k=1,\ldots,N^\text{wp}N^\text{st} \}.
\end{equation*} 

We first apply normalization and log-transformation to the data $ \mathcal{H}$,
\begin{equation*}
    (\bar{x}_k,\bar{z}_k),\bar{y}_k = \left( \log \left(\frac{2x_k}{ L^\text{base,ref}}\right),\log \left( \frac{z_k}{T^\text{ref}} \right) \right), \log  \left( \frac{2y_k}{B^\text{ref}}\right)
\end{equation*}
for each $k=1,\ldots,N^\text{wp}N^\text{st}$. The goal of the fitting procedure is to find a fit $f^\text{hull}$ such that $f^\text{hull}((\bar{x}_k,\bar{z}_k))\approx \bar{y}_k$. 

We use a class of functions of the softmax-affine form \citep{HKA16} with negative exponential terms,
\begin{equation} \label{eq:fit_func}
    \begin{aligned}
    f^\text{hull}(\bar{x},\bar{z}) & = \frac{1}{\mu}\log \Bigg( \exp (\beta_0 + 
	\begin{bmatrix} \bar{x} & \bar{z}\end{bmatrix}
   \boldsymbol{\alpha}_0 ) \\ 
   &- \sum_{m=1}^{N^\text{neg}} \exp (\beta_m + \begin{bmatrix} \bar{x} & \bar{z}\end{bmatrix}
   \boldsymbol{\alpha}_m) \Bigg),
   \end{aligned}
\end{equation}
where $N^\text{neg}$ is a constant number of negative exponential terms, and $\mu\in \mathbb{R}_{++},\boldsymbol{\beta}\in \mathbb{R}^{N^\text{neg}+1}, \boldsymbol{\alpha}_0,\ldots,\boldsymbol{\alpha}_{N^\text{neg}} \in\mathbb{R}^2$ are fitting parameters. The constrained nonlinear least-squares fitting problem is
\begin{equation*}
    \begin{aligned}
        \underset{\mu,\boldsymbol{\beta}, \boldsymbol{\alpha}_0,\ldots,\boldsymbol{\alpha}_{N^\text{neg}}}{\text{minimize}} \quad & \sum_{k=1}^{N^\text{wp}N^\text{st}} (f^\text{hull}(\bar{x}_k,\bar{z}_k) - \bar{y}_k)^2 \\
        \text{subject to} \quad & f^\text{hull}(\bar{x}_k,\bar{z}_k) \leq \bar{y}_k, \; k=1,\ldots, N^\text{wp}N^\text{st}.
    \end{aligned}
\end{equation*}
The constraints ensure that the fit is conservative, i.e., the approximated half-ordinate is always smaller than the true one.

Once the optimal parameters are found, we can formulate a posynomial positioning constraint by reversing the log-transformations in \eqref{eq:fit_func}. Consider a symmetrical space with corner coordinates $((x,z),y)$ and a scaled hull with dimensions $L^\text{base}, B$, and $T$. The positioning constraint becomes
\begin{equation*}
    \begin{aligned}
    &\Bigl(\frac{2y}{B}\Bigr)^\mu + \sum_{m=1}^{N^\text{neg}} e^{\beta_m}\Bigl(\frac{2x}{L^\text{base}}\Bigr)^{\alpha_{m1}}\Bigl(\frac{z}{T}\Bigr)^{\alpha_{m2}} \\ 
    & \leq  e^{\beta_0}\Bigl(\frac{2x}{L^\text{base}}\Bigr)^{\alpha_{01}}\Bigl(\frac{z}{T}\Bigr)^{\alpha_{02}}.
    \end{aligned}
\end{equation*}
\begin{figure}
\centering
\includegraphics[width=0.5\textwidth]{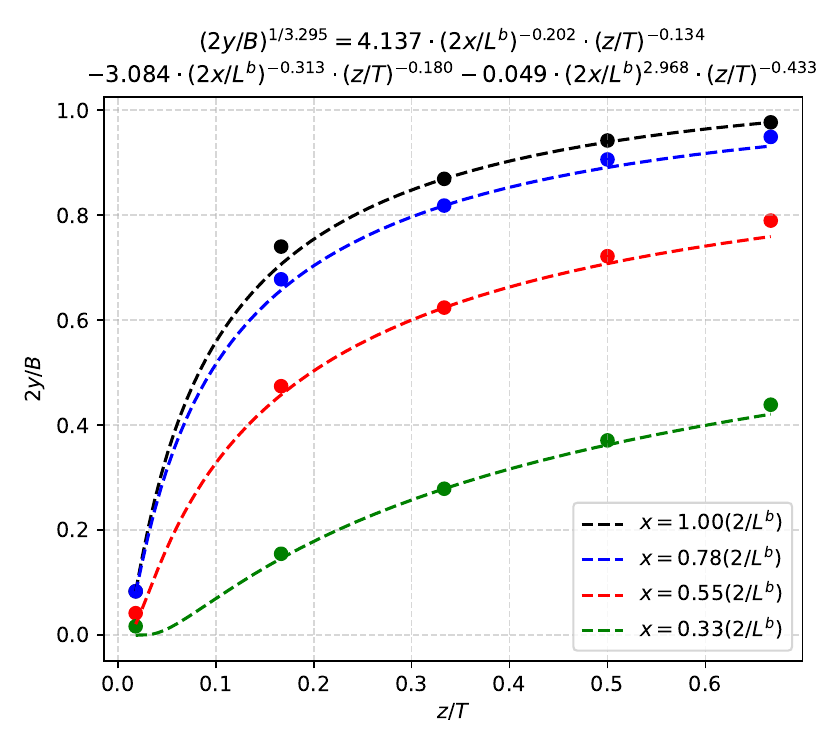}
\caption{Analytical surrogate function approximation of a ro-pax ferry hull forebody surface geometry. The four lines correspond to hull forms in four transverse planes located between amidships and the forward perpendicular. The circles indicate the actual half-ordinates of the reference hull form. A posynomial model with two negative monomial terms approximates the hull-form data set with a root mean square error of 1.5\%.}\label{fig:fit}
\end{figure}

\begin{figure}
\centering
\includegraphics[width=0.4\textwidth]{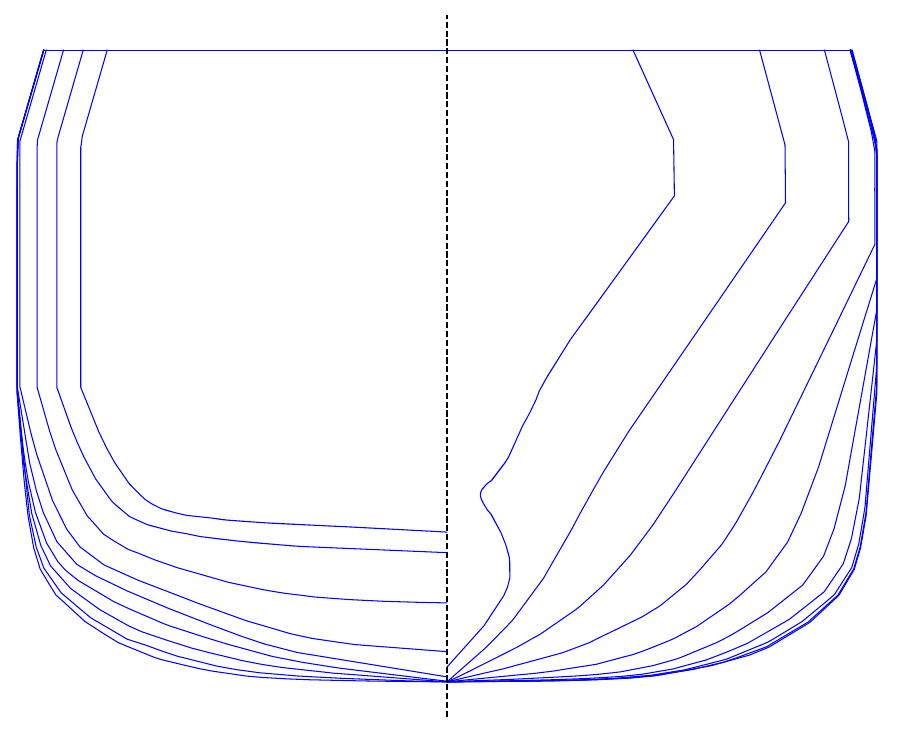}
\caption{Body plan of the reference hull form.}\label{fig:body_plan}
\end{figure}

Figure \ref{fig:fit} shows that a function of the form \eqref{eq:fit_func} with only two negative exponential terms ($N^\text{neg}=2$) provides an excellent approximation of a ro-pax forebody (Fig. \ref{fig:body_plan}). The incurred root mean square error is only 1.5\%.
\subsection{Midship arc length integral} \label{sec:simpson}
The frictional resistance encountered by the hull is a function of the hull's wetted surface area. Our approach is to compute the arc length (i.e., girth) of the submerged midship section and then multiply the arc length by the overall hull length and a correction factor.

Let the data set $\mathcal{H}^\text{mid}$ represent half-ordinates of a reference ship's midship section at an odd number $N^\text{wp}\geq 3$ of waterplanes from the keel to the waterline,
\begin{equation*}
    \mathcal{H}^\text{mid} = \{ (z_k,y_k) \mid k=1,\ldots,N^\text{wp} \}.
\end{equation*}
The spacing between the waterplanes is a constant $h=(z_{N^\text{wp}}-z_1)/(N^\text{wp}-1)$.
Finite-difference approximations of the derivatives $dy/dz=y'$ at each point are:
\begin{itemize}
    \item For the bottommost waterplane $k=1$,
    \begin{equation*}
        y'_1 = \frac{-3y_1 + 4y_2-y_3}{2h}.
    \end{equation*}
    \item For the intermediate waterplanes $k=2,\ldots,N^\text{wp}-1$,
    \begin{equation*}
        y'_k = \frac{y_{k+1} -y_{k-1}}{2h}.
    \end{equation*}
    \item For the topmost waterplane $k=N^\text{wp}$,
    \begin{equation*}
        y'_{N^\text{wp}} = \frac{3y_{N^\text{wp}} - 4y_{N^\text{wp}-1} +y_{N^\text{wp}-2}}{2h}.
    \end{equation*}
\end{itemize}
We take the hull bottom from centerline to $y_1$ as flat. Using Simpson's 1/3 rule for numerical integration, we get the approximation
\begin{equation} \label{eq:arc_ref}
    l^\text{arc}_\text{ref} \approx 2y_1+ 2\frac{h}{3} \sum_{k=1}^{N^\text{wp}}S_k\sqrt{1+(y'_k)^2},
\end{equation}
where $\mathbf{S}=(1,4,2,4,\ldots,2,4,1)$ is a vector of Simpson's multipliers.

The expression \eqref{eq:arc_ref} applies to the reference hull with given design draft $T^\text{ref}$ and waterline beam $B^\text{ref}$. When the hull is scaled to new dimensions $B$ and $T$, the interval $h$ is scaled by a factor $T/T^\text{ref}$, and each half-ordinate position $y_k$ is scaled by a factor $B/B^\text{ref}$. In this case, the new arc length approximation takes the form
\begin{equation*}
    \begin{aligned}
    l^\text{arc} &\approx 2y_1 \frac{B}{B^\text{ref}} + 2\frac{T}{T^\text{ref}} \frac{h}{3} \sum_{k=1}^{N^\text{wp}}S_k\sqrt{ r_k^\text{arc}}, \\
    r_k^\text{arc}  & \geq 1+ \left( \frac{B}{B^\text{ref}} \right)^2  \left(\frac{T}{T^\text{ref}} \right)^{-2}  (y'_k)^2, \; k=1,\ldots,N^\text{wp}.
    \end{aligned}
\end{equation*}
Here $l^\text{arc}$ is a posynomial in $T$,$B$ and $\mathbf{r}^\text{arc}$. The constraints are valid posynomial inequalities in $r^\text{arc}_k, B$, and $T$.
\section{Log-convex ship design model} \label{sec:desig_model}
This section describes a physics-based model that captures the key naval-architectural principles governing the design of a battery-electric ro-pax ferry. 
The model is expressed as a set of posynomial inequalities which we can reformulate to the form $g(\mathbf{x}_i) \leq 1$, where $g$ is a posynomial function \eqref{eq:posy}. 
Hence, the model we describe is compatible with the problem formulation described in Section \ref{sec:logcvx_model}. 
Table \ref{tbl:variant_vars} lists the elements of the decision variable vector $\mathbf{x}_i$. All the constraints and the associated decision variables apply to each $i\in\mathcal{N}$, but we drop the index for clarity. 
\begin{figure*}
\centering
\includegraphics[width=0.9\textwidth]{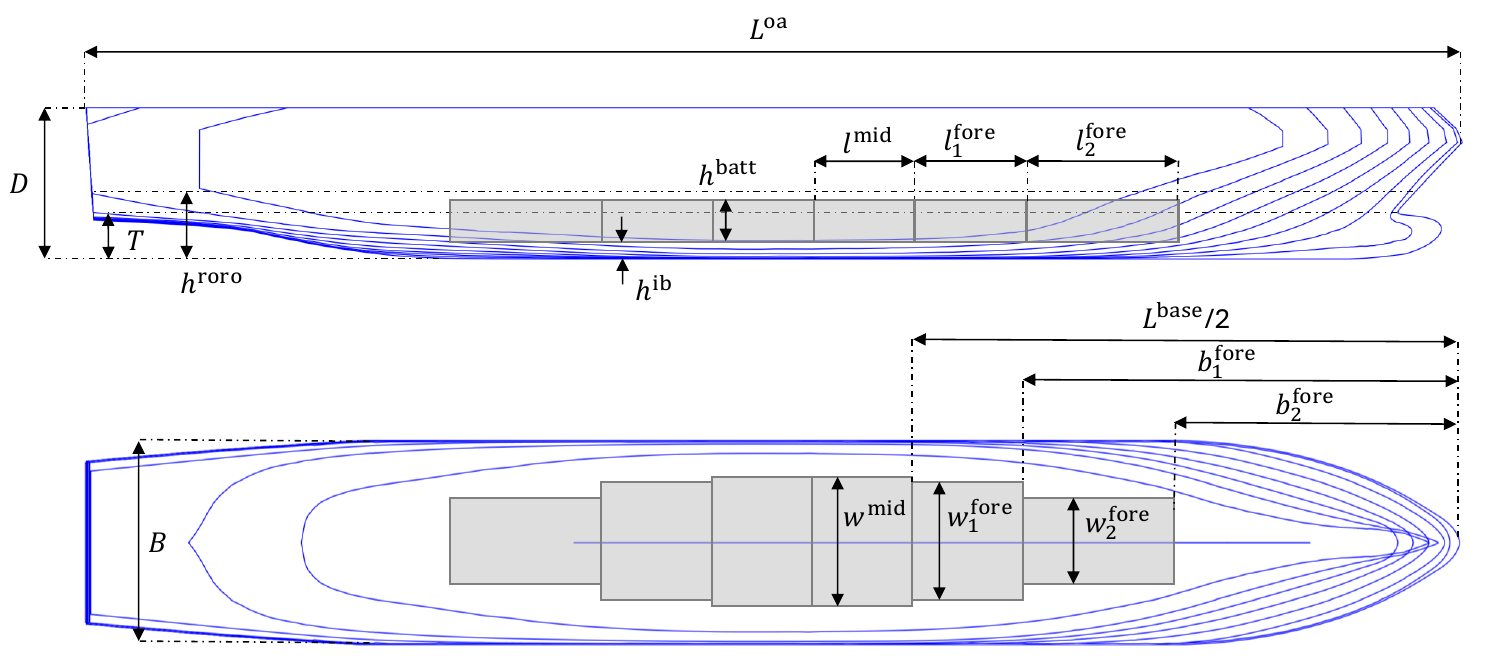}
\caption{Design variables for hull dimensioning and general arrangement of battery spaces. The spaces are symmetrical with respect to a transverse plane amidships. The number of spaces in the midship section is a function of the length ratio $L^\text{oa}/L^\text{base}$.}\label{fig:notation}
\end{figure*}
\begin{table}
\caption{Battery-electric ro-pax ferry design model decision variables.}\label{tbl:variant_vars}
\begin{tabular}{l l}
\hline
Symbol & Description \\ 
\hline
\multicolumn{2}{l}{\textit{Performance attributes}}   \\
$v \in \mathbb{R}_{++}$ & Cruising speed  \\
$s \in \mathbb{R}_{++}$ & Cruising range  \\
$q^\text{pax} \in \mathbb{R}_{++}$ & Passenger capacity  \\
$q^\text{bed} \in \mathbb{R}_{++}$ & Bed capacity  \\
$q^\text{car} \in \mathbb{R}_{++}$ & Passenger vehicle capacity  \\
$q^\text{truck} \in \mathbb{R}_{++}$ & Truck and trailer capacity  \\
\multicolumn{2}{l}{\textit{Design variables}}   \\
$L^\text{base}\in \mathbb{R}_{++}$ & Baseline hull length \\
$L^\text{oa}\in \mathbb{R}_{++}$ & Overall hull length \\
$L^\text{sup} \in \mathbb{R}_{++}$ & Superstructure length \\
$L^\text{pax} \in \mathbb{R}_{++}$ & Public space deck length \\
$T\in \mathbb{R}_{++}$ & Design draft \\
$B\in \mathbb{R}_{++}$ & Design waterline beam \\
$D \in \mathbb{R}_{++}$ & Hull girder depth  \\
$P^\text{prop} \in \mathbb{R}_{++}$ & Propulsion line power rating  \\
$h^{\text{batt}}\in \mathbb{R}_{++}$ & Height of battery space \\
$h^{\text{ib}}\in \mathbb{R}_{++}$ & Vertical distance of battery deck \\
& from baseline (keel) \\
$h^{\text{roro}}\in \mathbb{R}_{++}$ & Vertical distance of main deck \\
& from baseline (keel) \\
$\mathbf{l}^{\text{fore}}\in \mathbb{R}_{++}^2$ & Lengths of forebody battery spaces \\
$l^{\text{mid}}\in \mathbb{R}_{++}$ & Length of midship battery space \\
$\mathbf{w}^{\text{fore}}\in \mathbb{R}_{++}^2$ & Widths of forebody battery spaces \\
$w^{\text{mid}}\in \mathbb{R}_{++}$ & Width of midship battery space \\
$\mathbf{b}^{\text{fore}}\in \mathbb{R}_{++}^2$ & Distance of forebody battery space \\
& bulkheads from forward perpendicular \\
$t^\text{bp}  \in \mathbb{R}_{++}$ & Thickness of bottom shell plating \\
\multicolumn{2}{l}{\textit{Auxiliary variables}}   \\
$u \in \mathbb{R}_{++}$ & Utility from achieving  \\
 & performance goals  \\
$\mathbf{r}^\text{arc}\in \mathbb{R}_{++}^{N^\text{wp}}$ & Auxiliary terms for numerical  \\
 & integration of midship arc length \\
 $\mathbf{r}^\text{pos}\in \mathbb{R}_{++}^{3}$ & Auxiliary terms for battery  \\
 & space positioning \\
$C_{R,\text{std}} \in \mathbb{R}_{++}$ & Standard residual coefficient  \\
$k_\text{Fr} \in \mathbb{R}_{\geq 1}$ & High-Froude-number factor  \\
\hline
\end{tabular}
\end{table}
\subsection{Vertical force balance} \label{sec:vert_force_balance}
The ship is assumed to be in a vertical equilibrium state where buoyancy equals ship weight, $\nabla \rho^\text{sw}=W$. We model this requirement with the inequality
\begin{equation} \label{eq:weight_balance}
    \begin{aligned}
        & \nabla \rho^\text{sw}\geq W^\text{light} + W^\text{dead} \\
       \Rightarrow \; & C_BL^\text{oa}BT\rho^\text{sw}\geq W^\text{light} + W^\text{dead} \\
       \Rightarrow \; &  \frac{L^\text{base}}{L^\text{oa}}\underbrace{(C_B^\text{base, ref}-C_M^\text{ref})}_{<0} + C_M^\text{ref}\geq \frac{W^\text{light} + W^\text{dead}}{L^\text{oa}BT\rho^\text{sw}} \\
       \Rightarrow \; &  C_M^\text{ref}\geq \frac{W^\text{light} + W^\text{dead}}{L^\text{oa}BT\rho^\text{sw}} + \frac{L^\text{base}}{L^\text{oa}}\underbrace{(C_M^\text{ref}-C_B^\text{base, ref})}_{>0},
    \end{aligned}
\end{equation}
where lightweight and deadweight (in tons) are broken down as
\begin{equation*}
    \begin{aligned}
     & W^\text{light} = W^\text{steel} + W^\text{outfit} + W^\text{power}, \\
    & W^\text{dead} = W^\text{pay} + W^\text{fresh}.
    \end{aligned}
\end{equation*}
The inequality \eqref{eq:weight_balance} implies that ballast water weight is included implicitly in  deadweight. If the inequality does not hold as an equality at the optimum, then the difference is the ballast water weight.

Steel weight is calculated by using the actual or estimated area and thickness of each steel plate element,
\begin{equation*}
     W^\text{steel} =  \epsilon^\text{web}\rho^\text{steel}\sum_k N_kt_kA_k,
\end{equation*}
where $\epsilon^\text{web} >1$ is a coefficient for adding the weights of web frames and stiffeners.
Table \ref{tbl:plates} presents posynomial formulas for the area, quantity, and thickness of each element.

Outfitting weight is based on adjusted coefficients from \cite{WG77}. Energy storage and conversion system weight consists of batteries and the propulsion line. The formulas are
\begin{equation*}
    \begin{aligned}
        & W^\text{outfit} = 0.16N^\text{sup}L^\text{sup}B + 0.3L^\text{oa}B, \\
        & W^\text{power} = E^\text{batt}/\rho^\text{grav} + 0.83(P^\text{prop})^{0.7}.
    \end{aligned}
\end{equation*}
Payload is the sum of the quantity $q^\text{cargo}$ of each type of cargo multiplied by its unit weight $W^\text{cargo}$: $W^\text{pay} = \sum q^\text{cargo}W^\text{cargo}$, where $\text{cargo} \in \{\text{pax},\text{car},\text{truck}\}$. Freshwater is proportional to passenger and bed capacity, $W^\text{fresh} = q^\text{pax}W^\text{pax}_\text{fw} + q^\text{bed}W^\text{bed}_\text{fw}$.
\begin{table}
\caption{Steel plate element properties. Here $N^\text{bh}=6.5(L^\text{oa}/L^\text{base})^{1.4}$ is the number of transverse bulkheads. The plate thicknesses $t^\text{ib}$ and $t^\text{sd}$ are linear multiples of the variable $t^\text{bp}$ by the definition \eqref{eq:thicknesses}. The other non-variable (Table \ref{tbl:variant_vars}) symbols denote fixed parameters.}\label{tbl:plates}
\begin{tabular}{l l l l}
\hline
Plate & $N_k$ & $t_k$ & $A_k$ \\ 
\hline
Bottom plating & 1 & $t^\text{bp}$ & $0.5B\frac{(L^\text{oa})^{1.7}}{(L^\text{base})^{0.7}}$  \\
Inner bottom & 1 & $t^\text{ib}$ & $0.5B\frac{(L^\text{oa})^{1.7}}{(L^\text{base})^{0.7}}$ \\
Side shell & 2 & $t^\text{sp}$ & $L^\text{oa}D$  \\ 
Inner hull & 2 & $t^\text{sp}$ & $L^\text{oa}h^\text{roro}$  \\ 
Bulkheads & $N^\text{bh}$ & $t^\text{bh}$ & $0.9BT$  \\ 
Stern ramp & 1 & $t^\text{roro}$ & $Bh^\text{car} (N^\text{oa}-1) $  \\
Strength deck & 1 & $t^\text{sd}$ & $0.87B\frac{(L^\text{oa})^{1.15}}{(L^\text{base})^{0.15}}$  \\ 
Vehicle deck & $N^\text{oa}$ & $t^\text{roro}$ & $0.77B\frac{(L^\text{oa})^{1.2}}{(L^\text{base})^{0.2}}$  \\
Ro-ro shell & $N^\text{oa}$ & $t^\text{sup}$ & $1.8L^\text{oa} h^\text{car}$  \\ 
Superstructure & $N^\text{sup}$ & $t^\text{sup}$ & $2h^\text{sup}(L^\text{sup} + B)$  \\
shell & & & $+ L^\text{sup}B$ \\ 
Weather deck & 1 & $t^\text{sup}$ & $L^\text{sup}B$  \\      
\hline
\end{tabular}
\end{table}
\subsection{Resistance}
Ship resistance is modeled as a sum of contributions from frictional and residual components:
\begin{equation} \label{eq:resistance}
    R = \frac{\rho^\text{sw}}{2}v^2(C_FA_S + C_RBT).
\end{equation}
The frictional resistance coefficient and the wetted surface area are well approximated as $C_F=3.8\times10^{-3}(vL^\text{oa})^{-0.13}$ and $A_S=\nu_1C_B^{\nu_2}L^\text{oa}l^\text{arc}$. 

The residual resistance coefficient is a complex function of hull geometry and speed. Here we use the regression formula for twin-screw ships as presented in \cite{Bir19}, based on the original work of \cite{Hol98}. A standard value $C_{R,\text{std}}$ is first determined as a function of the Froude number $\text{Fr} = v/\sqrt{gL^\text{oa}}$ and block coefficient:
\begin{equation} \label{eq:CRstd}
    \begin{aligned}
     C_{R,\text{std}}^{1.93808} & \geq 162.588\text{Fr}^{2.67042}C_{B}^{7.98106} \\
     & + 3471.43\text{Fr}^{5.594}C_{B}^{3.58217} \\
    & + 0.0161083\text{Fr}^{-1.27831}C_{B}^{0.7862}.
    \end{aligned}
\end{equation}
The standard value is then multiplied by correction factors,
\begin{equation*}
        C_R = \frac{1}{10}C_{R,\text{std}} k_{\text{Fr}} (L^\text{oa})^{-0.1237} \left(\frac{B}{T}\right)^{0.2748}\left(\frac{L^\text{oa}}{B}\right)^{-0.5747},
\end{equation*}
where $k_{\text{Fr}}\geq 1$ accounts for increased residual resistance when the Froude number exceeds a critical threshold. This factor has the form
\begin{equation*}
    k_{\text{Fr}} \geq 74.9014 (\text{Fr}\, C_B)^{3.2} + 0.7.
\end{equation*}
\subsection{Energy and power}
The battery energy capacity equals the sum of energy required for propulsion and auxiliary hotel loads, $E^\text{batt}=E^\text{prop}+E^\text{aux}$, where
\begin{equation*}
        E^\text{prop} = \frac{k^\text{sm}sR}{\eta}, \quad E^\text{aux} = \frac{s}{v}P^\text{aux}N^\text{sup}BL^\text{sup}.
\end{equation*}
Here the parameter $k^\text{sm}$ is the \textit{sea margin}, which accounts for increased resistance in an average sea state relative to calm water. We also define $\eta$ as the propeller and power conversion efficiency, and $P^\text{aux}$ as the per-unit hotel power consumption.

The decision variable for the propulsion line power rating is constrained as $P^\text{prop}\geq vE^\text{prop}/s$. This is a posynomial inequality, because $E^\text{prop}$ is a function of $R$, which is in turn a posynomial \eqref{eq:resistance}.
\subsection{General arrangement}
Batteries are housed in bulkhead-separated spaces above the double bottom and below the main deck. The spaces are symmetrical with respect to a transverse plane amidships. The fore- and afterbodies house two spaces each. The maximum length of a battery space in the midship section is defined relative to the hull base length. The number of spaces in the midship section depends on the length ratio $L^\text{oa}/L^\text{base}$.

The geometry and position of each space are specified by its width, height, length, and the coordinates of a lower corner. Structural continuity requires that all the spaces have the same height. Figure \ref{fig:notation} illustrates the dimensioning and positioning variables associated with the battery spaces.

We apply the following positioning and volume constraints:
\begin{enumerate}
    \item Forebody battery spaces must be enclosed within the hull. We use the hull form surrogate defined in Section \ref{sec:hull_fit}, and apply a width margin as a fraction of beam $\epsilon^\text{dh}$ for a double hull below the main deck,
    \begin{equation*}
        \begin{aligned}
        &(r^\text{pos}_k)^\mu + \sum_{m=1}^{N^\text{neg}} e^{\beta_m}\Bigl(\frac{2b^\text{fore}_k}{L^\text{base}}\Bigr)^{\alpha_{m1}}\Bigl(\frac{h^\text{ib}}{T}\Bigr)^{\alpha_{m2}} \\ 
        & \leq  e^{\beta_0}\Bigl(\frac{2b^\text{fore}_k}{L^\text{base}}\Bigr)^{\alpha_{01}}\Bigl(\frac{h^\text{ib}}{T}\Bigr)^{\alpha_{02}}, \\
        & r^\text{pos}_k \geq \frac{w^\text{fore}_k}{B} + \epsilon^\text{dh} , \; k = 1, 2.
        \end{aligned}
    \end{equation*}
    \item Midship battery spaces must be enclosed within the hull. For these positioning constraints, we use the hull form surrogate evaluated at $x=L^\text{base}/2$,
    \begin{equation*}
        \begin{aligned}
        &(r^\text{pos}_3)^\mu + \sum_{m=1}^{N^\text{neg}} e^{\beta_m}\Bigl(\frac{h^\text{ib}}{T}\Bigr)^{\alpha_{m2}} \leq  e^{\beta_0}\Bigl(\frac{h^\text{ib}}{T}\Bigr)^{\alpha_{02}}, \\
        & r^\text{pos}_3 \geq \frac{w^\text{mid}}{B} + \epsilon^\text{dh}.
        \end{aligned}
    \end{equation*}
    \item Battery spaces do not overlap. We use the parameter $\delta\leq 1/4$ to denote the length of a midship battery space relative to the hull base length,
    \begin{equation*}
        \begin{aligned}
            &  b_2^\text{fore} + l_2^\text{fore} \leq b_1^\text{fore}, \; b_1^\text{fore} + l_1^\text{fore} \leq L^\text{base}/2, \\ 
            & l^\text{mid} \leq \delta L^\text{base}.
        \end{aligned}
    \end{equation*}
    \item The main deck (i.e., the bottommost ro-ro deck) is positioned above the battery spaces,
    \begin{equation*}
        h^\text{roro} \geq h^\text{ib} + h^\text{batt}.
    \end{equation*}
    \item Battery spaces have equal volume,
    \begin{equation*}
        l^\text{mid}w^\text{mid}=l^\text{fore}_1w^\text{fore}_1, \; l^\text{fore}_1w^\text{fore}_1=l^\text{fore}_2w^\text{fore}_2.
    \end{equation*}
    \item The total capacity of all the battery spaces is equal to or greater than the energy demand,
    \begin{equation} \label{eq:batt_cap}
        \left[ \frac{1}{\delta} \left( \frac{L^\text{oa}}{L^\text{base}}  - 1 \right) + 4 \right] \rho^\text{vol}h^\text{batt}w^\text{mid}l^\text{mid} \geq E^\text{batt}.
    \end{equation}
\end{enumerate}

The last constraint \eqref{eq:batt_cap} permits a fractional number of battery spaces in the midship section (but not a negative number, because we also require $L^\text{oa}/L^\text{base}\geq 1$). The underlying assumption is that the full length of the midship section, enclosed between transverse bulkheads, is allocated to batteries. For example, if $\delta=0.1$ and $L^\text{oa}/L^\text{base}=1.05$, then a single battery space is credited to the midship section, with dimensions $w^\text{mid},h^\text{batt},l^\text{mid}/2$ and a capacity that is half that of the spaces in the fore- and afterbodies.

In addition to the battery positioning constraints listed above, we require that the strength deck at the vertical position $D$ is positioned above the main deck: $D \geq h^\text{roro} + h^\text{truck}$, where $h^\text{truck}$ is the fixed height of the main deck (double-height full length truck and trailer deck). 
\subsection{Deck space allocation}
A total of $N^\text{oa}$ full-length drive-through vehicle decks accommodate trucks, trailers, and passenger vehicles. Double-height trucks and trailers take space from two vertically adjacent decks.
Public spaces are housed in a dedicated hull block at the fore end of the superstructure, with $N^\text{pax}$ decks and length $L^\text{pax}$. 
The remaining space in the superstructure is allocated to cabins and an optional car deck as in the E-Flexer concept illustrated in Fig. \ref{fig:eflex}. 
Deck space constraints are written as follows:
\begin{enumerate}
    \item The sum of all space reservations does not exceed available deck space,
    \begin{equation*}
        \sum_{k\in \{\text{pax},\text{bed},\text{car},\text{truck}\}} A^kq^k \leq A^\text{tot},
    \end{equation*}
    where $A^\text{tot}$ is a conservative monomial lower bound on total deck area defined as
    \begin{equation*}
        \begin{aligned}
            & A^\text{tot}=BL^\text{sup}k^N\left[ \frac{(L^\text{oa})^{1.2}}{L^\text{sup}(L^\text{base})^{0.2}} \right]^{0.77N^\text{oa}/k^N}, \\
            & k^N = 0.77N^\text{oa}+N^\text{sup}.
        \end{aligned}
    \end{equation*}
    \item Double-height truck and trailer cargo is accommodated only by the main deck and upper full-length vehicle decks,
    \begin{equation*}
        A^\text{truck}q^\text{truck} \leq N^\text{oa} 0.77B\frac{(L^\text{oa})^{1.2}}{(L^\text{base})^{0.2}}.
    \end{equation*}
    \item Public spaces and cabins fit inside the superstructure, and the superstructure fits to the hull
    \begin{equation*}
         \sum_{k\in \{\text{pax},\text{bed}\}} A^kq^k \leq N^\text{sup}L^\text{sup}B, \quad L^\text{sup}\leq L^\text{oa}.
    \end{equation*}
    \item Public spaces fit inside the superstructure,
    \begin{equation*}
        L^\text{pax} \leq L^\text{sup}.
    \end{equation*}
    \item Public spaces have the required capacity,
    \begin{equation*}
         A^\text{pax}q^\text{pax} \leq N^\text{pax}L^\text{pax}B.
    \end{equation*}
\end{enumerate}
\subsection{Structural strength}
The ship hull must withstand external bending loads without failure. Global structural behavior is the response of the hull to loads acting along the entire length of the hull. At this level, the ship is idealized as a beam, called a \textit{hull girder}, that is loaded with deadweight and lightweight and supported by buoyancy. The bending response follows Euler--Bernoulli beam theory. 

The high-level stress constraint we impose is 
\begin{equation} \label{eq:stress}
    \frac{M^\text{des}}{Z} \leq \sigma^\text{max},
\end{equation}
where $M^\text{des}$ is the net design bending moment, $Z$ is the section modulus, and $\sigma^\text{max}$ is the maximum permissible stress. By taking the net moment as the sum of contributions from wave and still-water moments \citep[Section 5.4]{RRT26}, we get
\begin{equation} \label{eq:moment}
    M^\text{des} = \vert M^\text{wv} \vert + \vert M^\text{sw} \vert = 1.12(L^\text{oa})^2B(C_B+0.7). 
\end{equation}
\begin{figure}
\centering
\includegraphics[width=0.45\textwidth]{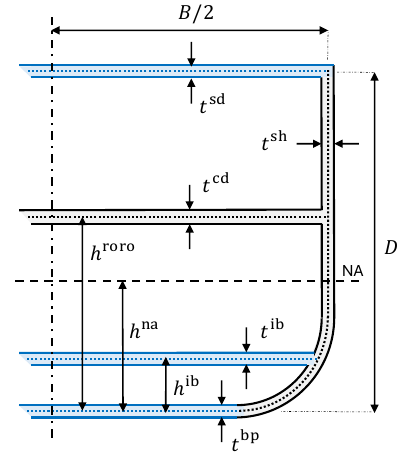}
\caption{Hull girder structural cross-section geometry. Bending stress is carried primarily by the bottom shell, inner bottom, and strength deck, which are highlighted in blue.}\label{fig:cross_section}
\end{figure}

The section modulus, which relates the bending moment to the maximum bending stress, is a function of the midship structural cross-section geometry (Fig. \ref{fig:cross_section}). The plate thicknesses are related by the ratios of the minimum permissible thicknesses:
\begin{equation} \label{eq:thicknesses}
    t^\text{ib} = \underbrace{(t^\text{ib}_\text{min}/t^\text{bp}_\text{min})}_{r^\text{ib}}t^\text{bp}, \; t^\text{sd} =  \underbrace{(t^\text{sd}_\text{min}/t^\text{bp}_\text{min})}_{ r^\text{sd}} t^\text{bp}.
\end{equation}
For the purpose of section modulus modeling only, we assume the ratio $h^\text{ib}/D = \psi$ with a fixed parameter $\psi$.

Bending stress is carried primarily by the bottom shell, inner bottom and strength deck. 
Since the weight of the cross-section is concentrated in the double bottom, the  strength deck carries the maximum stress and $Z=Z^\text{sd}$. 

The distance from the neutral axis to the strength deck is $D-h^\text{na}$, where
\begin{equation} \label{eq:neutral_exis}
    h^\text{na}=\frac{\psi D t^\text{ib}+Dt^\text{sd}}{t^\text{bp}+t^\text{ib}+t^\text{sd}} = \frac{D(\psi r^\text{ib}+r^\text{sd})}{1 + r^\text{ib} + r^\text{sd}}.
\end{equation}
The strength deck section modulus relates to the cross-section area moment of inertia about the neutral axis by
\begin{equation} \label{eq:sd_position}
    Z^\text{sd} = \frac{I^\text{na}}{D-h^\text{na}}.
\end{equation}
Here $I^\text{na}$ is a function of the cross-section principal dimensions and plate thicknesses:
\begin{equation} \label{eq:area_moment}
    \begin{aligned}
    I^\text{na} & = Bt^\text{bp}(-h^\text{na})^2+Bt^\text{ib}(\psi D-h^\text{na})^2+Bt^\text{sd}(D-h^\text{na})^2 \\
     & =BD^2t^\text{bp} \Bigl[ \phi^2 + r^\text{ib}(\psi - \phi)^2 + r^\text{sd}(1-\phi)^2 \Bigr],
    \end{aligned}
\end{equation}
where 
\begin{equation*}
    \phi = \frac{\psi r^\text{ib} + r^\text{sd}}{1 + r^\text{ib} + r^\text{sd} }.
\end{equation*}

By substituting \eqref{eq:moment}--\eqref{eq:area_moment} into \eqref{eq:stress}, we find that the stress constraint imposes a monomial upper bound on a posynomial:
\begin{equation}
     M^\text{des} \leq \sigma^\text{max} BDt^\text{bp} \phi^\text{bp}.
\end{equation}
Here $\phi^\text{bp}$ collects all the fixed parameters from \eqref{eq:neutral_exis} to \eqref{eq:area_moment}.
\subsection{Intact transverse stability}
A ship is transversely \textit{stable} by design when it rights itself from a small angle of heel.
The \textit{metacenter} is the position on the hull vertical centerline where the buoyancy force vector and the centerline intersect for a small angle of heel. \textit{Metacentric height} $h^\text{gm}$ is the vertical distance from the center of gravity to the metacenter:
\begin{equation} \label{eq:meta_height}
    h^\text{gm} = h^\text{kb} + h^\text{bm} - h^\text{kg},
\end{equation}
where $h^\text{kb}$ is the distance from the keel to the center of buoyancy, $h^\text{bm}$ is the distance from the center of buoyancy to the metacenter, and $h^\text{kg}$ is the distance from the keel to the center of gravity. A stable design requires $h^\text{gm}>0$.

Buoyancy acts at the centroid of the displaced water volume. The length of the straight midship section has a negligible effect on the vertical coordinate of the centroid. This property implies that the centroid of the immersed midship transverse plane is approximately equal to the centroid of the total immersed volume of the hull:
\begin{equation*}
    h^\text{kb}\approx\frac{\int_0^T zy(z) dz}{\int_0^T y(z) dz}=k^\text{kb}T,
\end{equation*}
where $y(z)$ is the midship half-ordinate at $z$ (from the keel) and $k^\text{kb}$ is a constant that can be calculated from the reference hull form. 

Let $I^\text{wp}$ denote the moment of inertia of the waterplane area about its centroidal axis. Then $h^\text{bm}=I^\text{wp}/\nabla$, where
\begin{equation*}
    I^\text{wp} = \frac{2}{3}\int_0^{L^\text{oa}}y(x)^3 dx = \left(\frac{L^\text{oa}}{L^\text{base}}-\frac{3}{8}\right)\frac{B^3}{12}L^\text{base}
\end{equation*}
when the bow tapers linearly at the waterline over a distance $L^\text{base}/2$ and the afterbody is of full-beam width.

The positive metacentric height requirement \eqref{eq:meta_height} takes the form
\begin{equation} \label{eq:meta_height_nonposy}
    \begin{aligned}
        & k^\text{kb}T + \frac{1}{\nabla} \left(\frac{L^\text{oa}}{L^\text{base}}-\frac{3}{8}\right)\frac{B^3}{12}L^\text{base}-h^\text{kg} \geq \epsilon^\text{gm} \\
        \Rightarrow \;& k^\text{kb} + \frac{1}{12}\left(\frac{B}{T\sqrt{C_B}}\right)^2 \geq \frac{1}{T} \left(  \frac{B^3 L^\text{base}}{32\nabla} +\epsilon^\text{gm} + h^\text{kg} \right).
    \end{aligned}
\end{equation}

We make the observation that
\begin{equation} \label{eq:stability_mono}
    k^\text{kb} +\frac{1}{12} \left(\frac{B}{T\sqrt{C_B}}\right)^2 \approx (3+k^\text{kb})\left(\frac{B}{6T\sqrt{C_B}}\right)^{\frac{6}{ k^\text{kb}+3}}
\end{equation}
when $B/(T\sqrt{C_B})\approx6$. Since $B/(T\sqrt{C_B})$ only varies in a small neighborhood around 6 within a set of feasible hull forms, we can substitute the monomial \eqref{eq:stability_mono} for the left-hand side of \eqref{eq:meta_height_nonposy}. With this substitution, \eqref{eq:meta_height_nonposy} becomes a valid posynomial inequality when $h^\text{kg}$ is also expressed as a posynomial. 

Since ballast water weight is centered very close to the keel, we can write $h^\text{kg}=\sum_k W_kz_k/(\nabla\rho^\text{sw})$, where the sum is over the weights listed in Section \ref{sec:vert_force_balance}. The vertical positions $z_k$ are in turn expressed as posynomials, for example we can write $z_\text{batt}=h^\text{ib}+h^\text{batt}/2$. 
\section{Design example}
\subsection{Input data and implementation}
\begin{figure}
\centering
\includegraphics[width=0.48\textwidth]{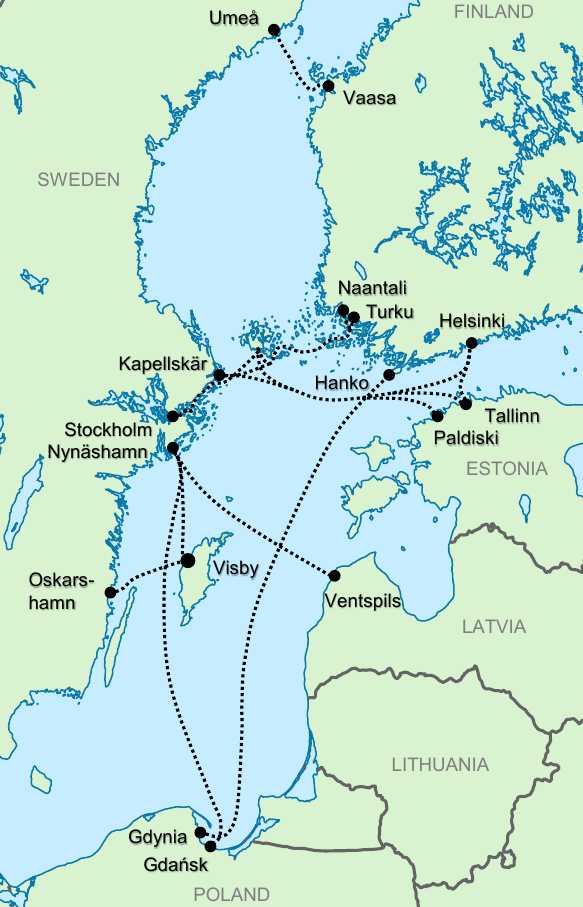}
\caption{Northern Baltic Sea ro-pax ferry service network.}\label{fig:routes}
\end{figure}
\begin{figure*}
\centering
\includegraphics[width=0.95\textwidth]{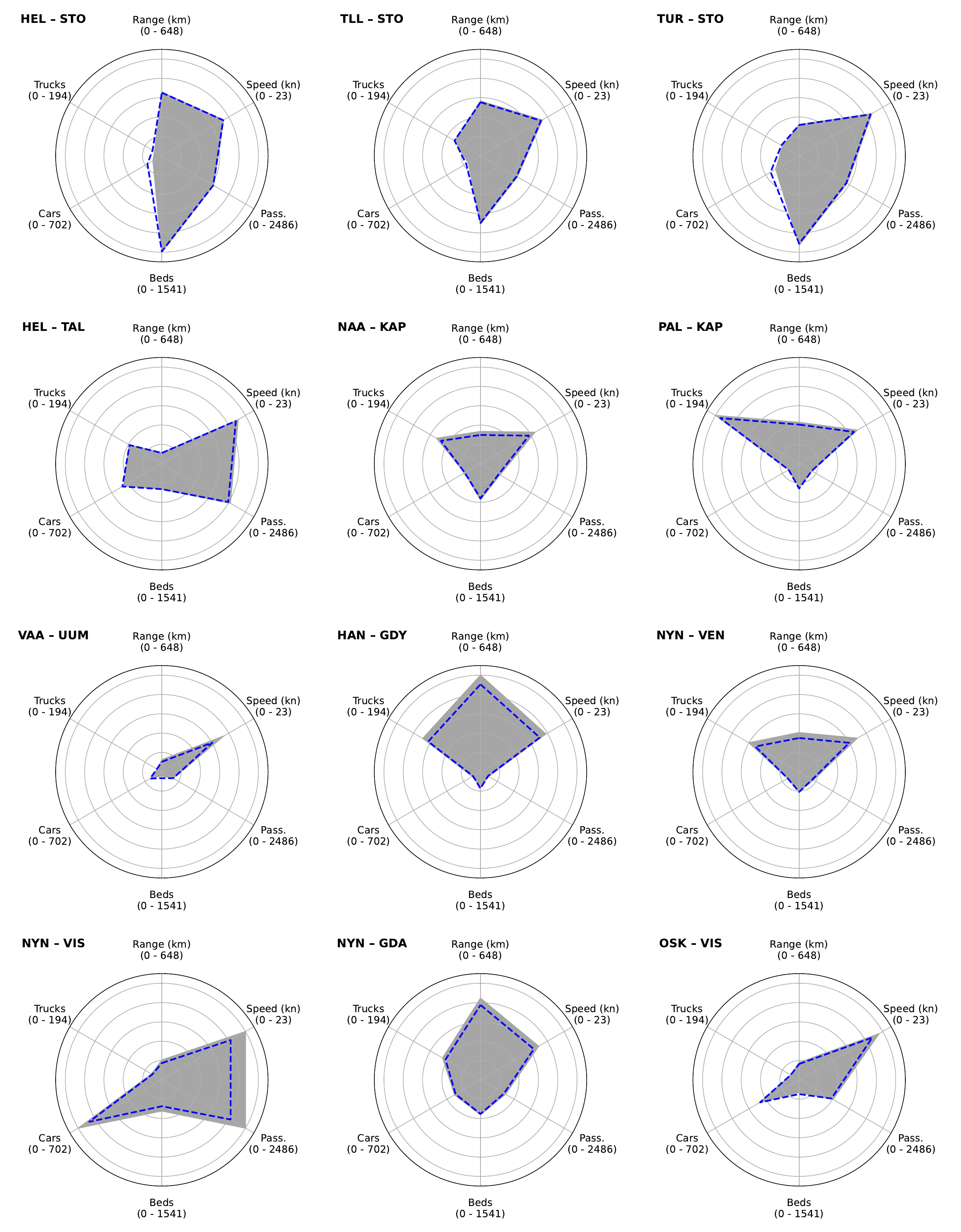}
\caption{Performance attribute goals (gray) and realized performance with a commonality degree of 90\% (dashed lines).}\label{fig:goals}
\end{figure*}

We consider 12 ($n=12$) real-world ro-pax routes in the northern Baltic Sea region (Fig. \ref{fig:routes}). Profiles of these routes range from a short daytime shuttle service to an overnight cruise. Figure \ref{fig:goals} shows performance attribute goal values for variants designed for each route.

Figs. \ref{fig:body_plan} and \ref{fig:notation} illustrate the reference hull with parameters $C_B^\text{base, ref}=0.561$ and $C_M^\text{ref}=0.855$. The hull shape surrogate function is the same one as that shown in Fig. \ref{fig:fit}. Volumetric and gravimetric energy densities of battery spaces are $\rho^\text{vol}=167$ MJ/m\textsuperscript{3} and $\rho^\text{grav}=400$ MJ/t. Values of other parameters are found in the implementation code at \url{http://www.github.com/ajritari/ship-family}.

We use the interior-point solver Clarabel \citep{GC26} to solve the problem instances. 
An instance of the regularized convex problem with element-wise regularization terms has 1740 variables and 3312 constraints.
The total solve time of the regularized convex problem and the polishing step is on the order of one second on a single 2.25 GHz CPU core.
\subsection{Platform configurations}
\begin{figure*}
\centering
\includegraphics[width=1.0\textwidth]{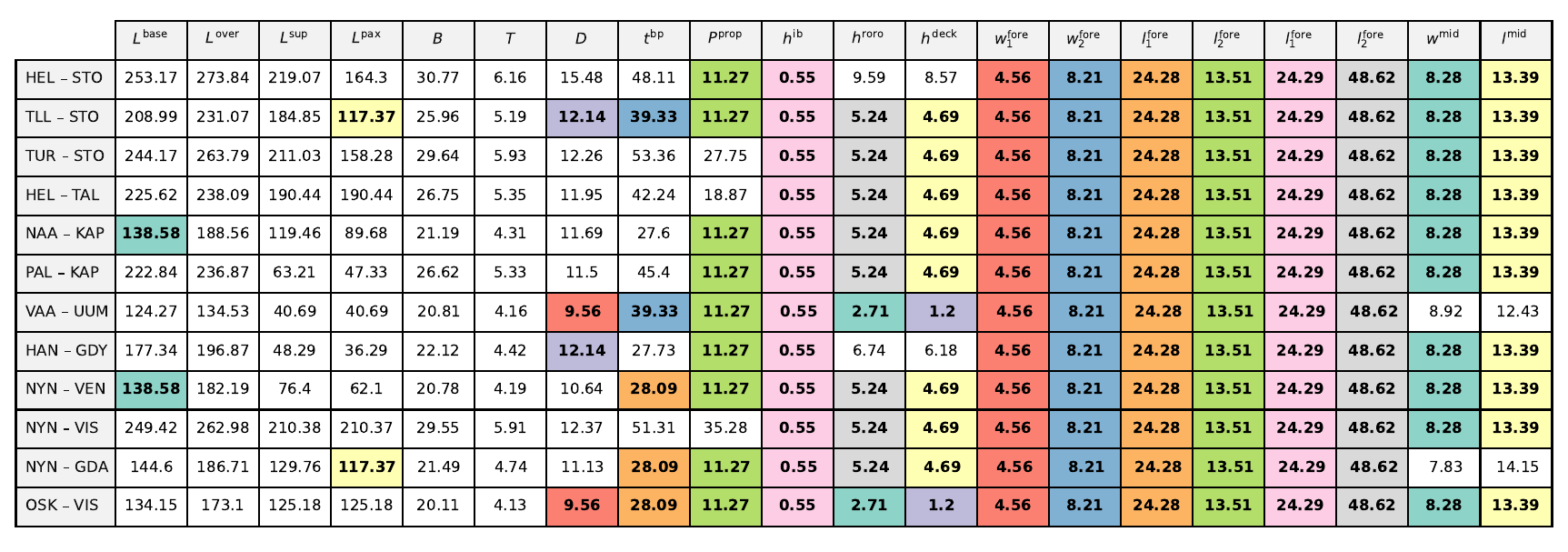}
\caption{Platform configuration and variant attributes with a commonality degree of 50\% evaluated after the polishing step. Propulsion line rated power $P^\text{prop}$ is given in megawatts and reference plate thickness $t^\text{bp}$ in millimeters. Other variables are given in meters. The highlighted cells denote common designs. The colors distinguish variant groups that share the same optimal variable value within the group.}\label{fig:opt_config1}
\end{figure*}

\begin{figure*}
\centering
\includegraphics[width=1.0\textwidth]{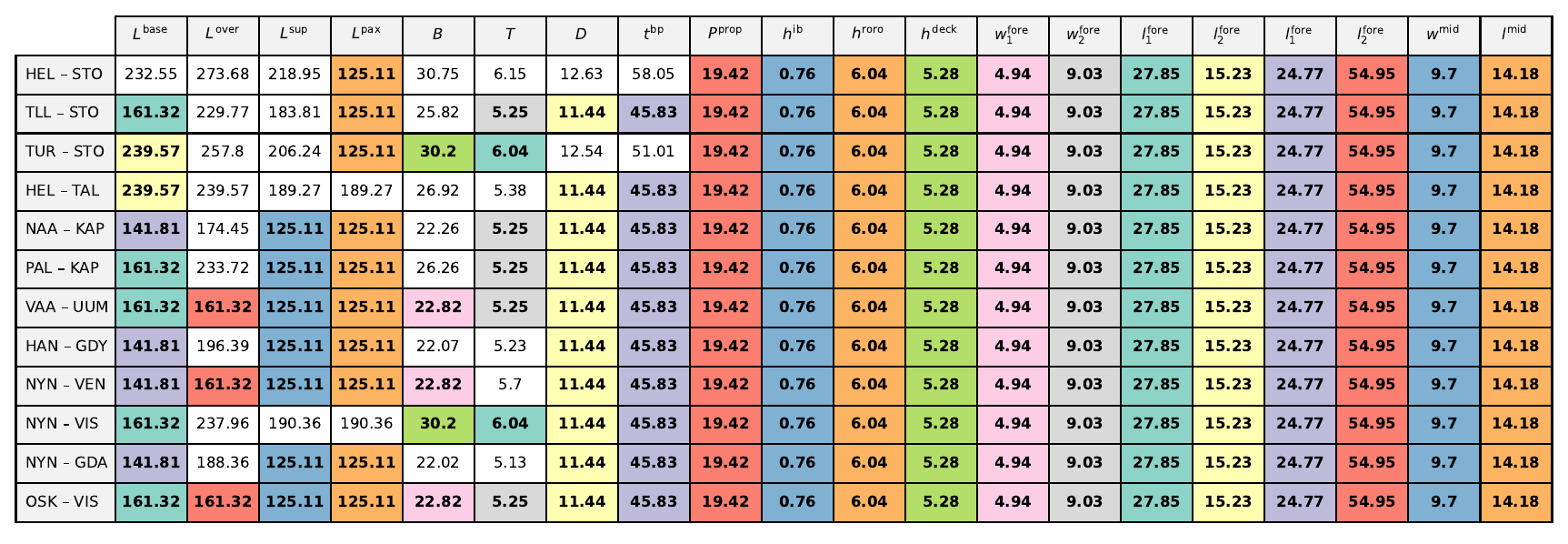}
\caption{Optimal platform configuration and variant attributes with a commonality degree of 74\%.}\label{fig:opt_config2}
\end{figure*}

Figs. \ref{fig:opt_config1} and \ref{fig:opt_config2} show the optimal platform configurations and variant attributes for two problem instances with commonality degrees of 50\% and 74\%, where \textit{commonality degree} is defined as the number of equal commonality pairs over all possible pairs. In the first case, commonality is achieved almost entirely by standardizing the battery space dimensions and vertical positions. Notice that although a group of variants uses identical standard battery spaces, the total battery space capacity may differ among these variants because the number of battery spaces in the midship section is a function of the length factor $L^\text{oa}/L^\text{base}$. Also, the installed battery capacity can differ, since the battery space volume is only the upper bound for installed capacity.

When the family commonality degree increases from 50\% to 74\%, standard hull forms start to emerge. The variants VAA--UUM and OSK--VIS are identical, and NYN--VEN shares a superstructure with the first two. TUR--STO and NYN--VIS share the same submerged midship cross-section geometry. The superstructure appears to be the easiest hull element to standardize across the whole family, given the nearly uniform overall length and the ease with which the width of the box-like shape can be customized. Another interesting observation is that there is no separate cabin block behind the public spaces in seven variants (i.e., $L^\text{pax}=L^\text{sup}$). Cabins below the public space block either meet the bed capacity goal fully, or, in some cases, make a small sacrifice of the targeted bed capacity.
\subsection{Commonality versus performance tradeoff}
\begin{figure}
\centering
\includegraphics[width=0.45\textwidth]{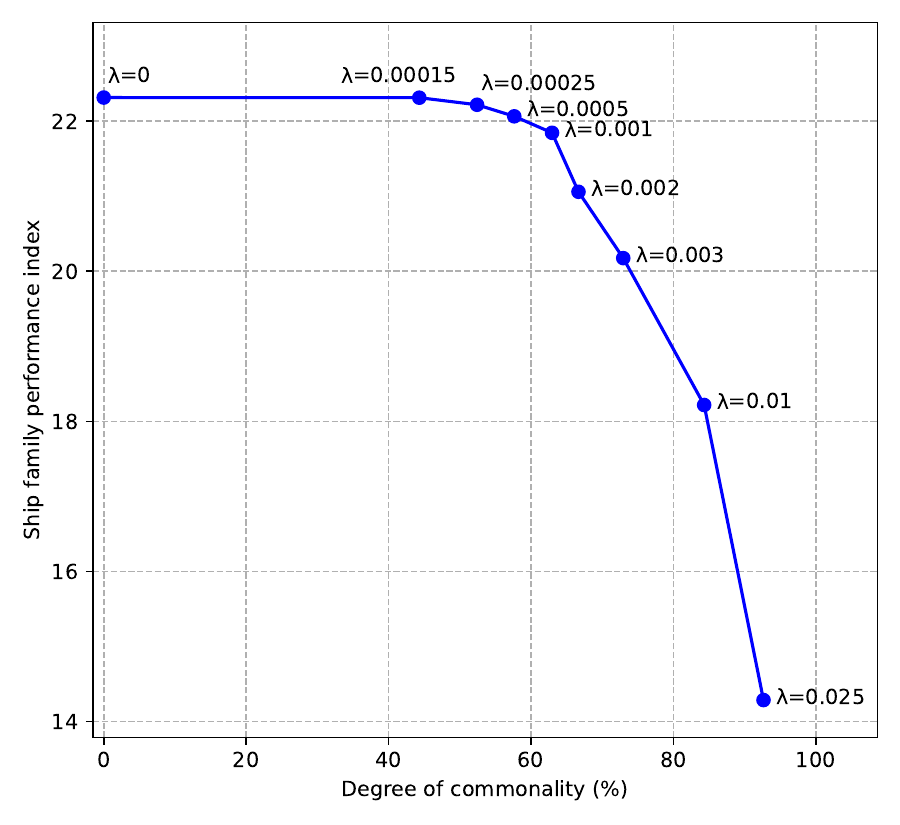}
\caption{Effect of sweeping the regularization penalty $\lambda$ on family performance and commonality degree. The performance index is the optimal value of the objective evaluated after polishing.}\label{fig:tradeoff}
\end{figure}

We now run a sweep of the regularization penalty $\lambda$ to observe the effect on the ship family performance and degree of commonality. Figure \ref{fig:tradeoff} plots the results. With $\lambda=0$, each ship is fully customized and achieves maximum performance by satisfying each performance attribute goal value. As $\lambda$ is initially increased from zero, an interesting effect is observed. With a commonality degree of up to 45\%, there is negligible performance degradation due to commonality. This is because ships on the short routes can easily fit their batteries into standardized spaces. As the commonality degree increases, the curve starts to bend over because the hull forms are no longer fully customized.
\subsection{Sensitivity of platform coupling constraints}
Standard convex optimization solvers implement primal-dual interior-point algorithms and return the optimal dual variable values automatically. The dual variables provide useful insights about the solution because they encode the sensitivity of all the constraints in the neighborhood of the optimal solution \citep{BV04}. 

Consider the log-convex problem formulation \eqref{eq:reg_lcvx} in the polishing stage as described in Section \ref{sec:polish}. With the reverse variable transformation $x^\text{plat}_{cj} = \exp\bar{x}^\text{plat}_{cj}$ we can express the platform equality constraints \eqref{eq:plat_constr} as
\begin{equation} \label{eq:perturbation}
    \frac{ x^\text{plat}_{cj}}{x_{ij}} =s_{ij}, \; i\in c,
\end{equation}
for each $c$ of $j$. Let $\mathbf{s}$ represent a vector of the right-hand sides and $\mathbf{s}=\mathbf{1}$ the original polishing problem. If instead $s_{ij}<1$, the corresponding ratio is reduced, forcing $ x^\text{plat}_{cj}<x_{ij}$, and with $s_{ij}>1$ the ratio becomes larger. The perturbation of $s_{ij}$ is interpreted as \textit{decoupling} of variable $j$ of ship $i$ from the size class.

Let $p^*(\mathbf{s})$ denote the optimal objective value of the untransformed log-convex problem as a function of $\mathbf{s}$. Then the dual variables $\tau_{ij}$ associated with the equality constraints give the sensitivity of the objective to changes in the prescribed ratios (i.e., deviations of $\mathbf{s}$ from unity),
\begin{equation*}
    \frac{\partial \log p^*(\mathbf{s})}{\partial \log s_{ij}} = \tau_{ij}
\end{equation*}
evaluated at $\mathbf{s}=\mathbf{1}$ \citep{Hob13}. The sensitivities are fractional. For example, if $\tau_{ij}=-0.5$, then if we force a larger ratio \eqref{eq:perturbation} by 1\% ($s_{ij}=1.01$) and re-run the optimization, we can expect the optimal objective value to decrease by 0.5\%.

\begin{figure}
\centering
\includegraphics[width=0.5\textwidth]{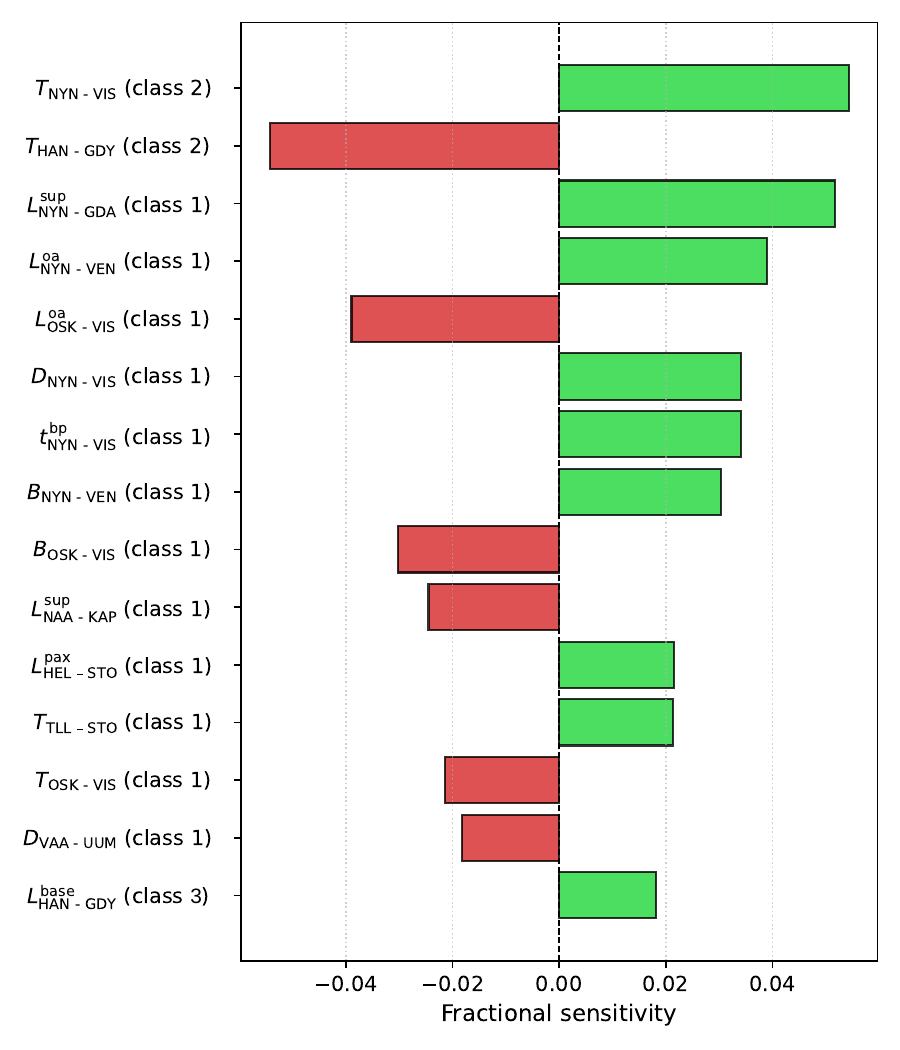}
\caption{Most sensitive ship-to-platform couplings in the polishing stage for a problem instance with a commonality degree of 71\%.}\label{fig:sens}
\end{figure}

Figure \ref{fig:sens} shows the 15 most sensitive size class coupling constraints for a problem instance with a commonality degree of 71\%. In general, those variables that form the fewest platform couplings are also represented frequently among the constraints with the highest sensitivities. However, there are large sensitivity differences within just this group of 15 constraints. Therefore, the sensitivities can give valuable hints about the variables and ships that benefit the most from decoupling. For example, ships NYN-VIS and HAN-GDY form one size class for design draft. A small increase above the platform value in NYN-VIS (and decrease in HAN-GDY) can be expected to yield more than twice the benefit of the same action applied to any other decoupling of draft from a platform value.
\section{Conclusions}
The design of a platform-based ship family involves jointly deciding the platform configuration, size classes of platform elements, and non-platform parameters of each variant. This problem is difficult to solve exactly due to the combinatorial nature of platform selection and the coupling of large nonlinear multidisciplinary variant design problems. In this work, we have shown that if we restrict ourselves to special posynomial functional forms, we can formulate an effective heuristic for the ship family design problem.

With the use of posynomial models and the resulting log-convex optimization problem formulation, we achieve extremely efficient and reliable optimization. However, these advantages come at the cost of some modeling accuracy and fidelity for key naval-architectural principles in ship design. A simple method to improve the solution quality is to add a second polishing step to the optimization workflow. Starting from the solution of the convex polishing problem (with fixed commonality pairs), we then re-run the optimization using any local gradient-based solution method, with the approximated posynomial models replaced with high-fidelity non-posynomial models. Recently developed sequential log-convex optimization algorithms can effectively exploit the remaining log-convex structure \citep{KH23}.
\section*{Funding}
This work was supported by the Electric Ship Factory research project through Business Finland under grant 2100/31/2025.
\section*{Disclosure of large language model use}
We used Gemini 4 Neon to assist in the formulation of the numerical integration scheme in Section \ref{sec:simpson} and the group sparsity extension in Section \ref{sec:group_sparsity}.

\end{document}